\documentclass[a4paper,11pt]{article}

\newcommand{\PaperTitle}{Bi-Lipschitz heat coordinates and L\string^1-curvature estimates for Ricci flows}
\newcommand{\PaperAuthors}{Yu Li}

\usepackage[
  a4paper,
  top=1.05in,bottom=1.05in,
  left=1.00in,right=1.00in
]{geometry}
\usepackage[T1]{fontenc}
\usepackage{amsmath,amsthm,mathtools}
\usepackage{newtxtext,newtxmath} 
\usepackage{mathrsfs}
\DeclareFontFamily{U}{rsfs}{}
\DeclareFontShape{U}{rsfs}{m}{n}{<-6>rsfs5 <6-8>rsfs7 <8->rsfs10}{}
\usepackage{microtype}
\microtypesetup{protrusion=true,expansion=true}
\allowdisplaybreaks[4]

\usepackage{enumitem}
\setlist[enumerate]{leftmargin=2.5em,itemsep=0.25em,topsep=0.35em}
\setlist[itemize]{leftmargin=2.2em,itemsep=0.25em,topsep=0.35em}
\usepackage{booktabs,array,longtable,graphicx}

\usepackage{titlesec}
\titleformat{\section}{\normalfont\Large\bfseries}{\thesection}{0.75em}{}
\titleformat{\subsection}{\normalfont\large\bfseries}{\thesubsection}{0.75em}{}
\titlespacing*{\section}{0pt}{2.6ex plus 0.8ex minus 0.2ex}{1.2ex plus 0.2ex}
\titlespacing*{\subsection}{0pt}{2.0ex plus 0.6ex minus 0.2ex}{0.9ex plus 0.2ex}
\usepackage{fancyhdr}
\fancypagestyle{plain}{%
  \fancyhf{}%
  \fancyfoot[C]{\thepage}%
}

\usepackage[dvipsnames]{xcolor}
\definecolor{linkblue}{RGB}{20,67,128}
\definecolor{citegreen}{RGB}{25,105,80}
\definecolor{urlpurple}{RGB}{100,55,125}
\usepackage[
  colorlinks=true,
  linkcolor=linkblue,citecolor=citegreen,urlcolor=urlpurple,
  plainpages=false
]{hyperref}
\usepackage{bookmark}
\hypersetup{
  pdftitle={\PaperTitle},
  pdfauthor={\PaperAuthors}
}

\numberwithin{equation}{section}
\theoremstyle{plain}
\newtheorem{theorem}{Theorem}[section]
\newtheorem{proposition}[theorem]{Proposition}
\newtheorem{lemma}[theorem]{Lemma}
\newtheorem{corollary}[theorem]{Corollary}

\theoremstyle{definition}

\theoremstyle{remark}
\newtheorem{remark}[theorem]{Remark}

\newcommand{\R}{\mathbb R}
\newcommand{\dd}{\mathrm{d}}
\newcommand{\DD}{\mathrm{D}}
\newcommand{\Scal}{\mathrm{R}}
\DeclareMathOperator{\Ric}{Ric}
\DeclareMathOperator{\Id}{Id}

\let\originalthebibliography\thebibliography
\renewcommand{\thebibliography}[1]{\originalthebibliography{#1}%
  \setlength{\itemsep}{1.5pt}\setlength{\parsep}{0pt}}

\usepackage{esint}
\newcommand{\W}{\mathcal W}
\DeclareMathOperator{\supp}{supp}
\newcommand{\eps}{\epsilon}
\DeclareMathOperator{\Rm}{Rm}
\newcommand{\Nash}{\mathcal N}
\newcommand{\Cyl}{\overline{\mathcal C}}

\newcommand{\dnu}{\dd\nu}
\newcommand{\dV}{\dd V}
\newcommand{\vU}{\vec{u}}
\title{Bi-Lipschitz heat coordinates and\\ $L^1$-curvature estimates for Ricci flows}
\author{Yu Li}
\date{}
\begin{document}
\maketitle
\begin{abstract}
We construct local bi-Lipschitz heat coordinates with arbitrarily
small distortion on generalized cylindrical singular strata of
noncollapsed Ricci flow limit spaces. As an application, we prove a
uniform $L^1$-curvature bound on the time slices for closed Ricci flows.
\end{abstract}
\tableofcontents

\section{Introduction}\label{sec:intro}

The Ricci flow, introduced by Hamilton \cite{Hamilton}, evolves a
Riemannian metric $g(t)$ on $M^n$ by
\[
 \frac{\partial}{\partial t}g(t)=-2\Ric_{g(t)}.
\]
Throughout this paper, we assume that $n\geq3$ and that $M$ is closed
and connected. Consider a closed Ricci flow
$(M^n,g(t))_{t\in[-T,0)}$ with $T<\infty$ and first singular time
zero. By Hamilton's extension theorem \cite[Theorem~14.1]{Hamilton},
$\max_M|\Rm_{g(t)}|\to\infty$ as $t\nearrow0$.
How are the singular points distributed on the final time slice?
How much curvature can concentrate near them as $t\nearrow0$?

Perelman's entropy formula and no-local-collapsing theorem
\cite{Perelman} give uniform estimates for parabolic rescalings near
a finite singular time. For Type~I Ricci flows, Naber \cite{Naber}
proved that parabolic rescalings about a fixed point subconverge
to a Ricci shrinker. Enders--M\"uller--Topping \cite{EMT} showed
that the limit is nonflat if the point is singular.
In Bamler's theory of $\mathbb F$-convergence
\cite{BamlerEntropy,BamlerCompact,Bamler}, each tangent metric flow
of a noncollapsed $\mathbb F$-limit is a metric soliton
\cite[Theorem~2.6]{Bamler}. These solitons describe the blow-up
geometry at a singular point as one approaches it from earlier times.

In \cite{FLspace}, Fang and the author introduced a spacetime distance
$d^*$ on closed Ricci flows and proved a weak compactness theorem.
The pointed Gromov--Hausdorff limits under a uniform lower bound
for the pointed Nash entropy are called noncollapsed Ricci flow limit
spaces. One example is the spacetime completion of the above closed
Ricci flow on $[-0.98T,0)$, which adds the final slice $Z_0$ \cite[Section~9]{FLspace}.

Let $\mathcal R$ and $\mathcal S$ denote the regular and singular sets
of a noncollapsed Ricci flow limit space $(Z,d_Z,\mathfrak t)$ over
$\mathbb I$. We use the subscript $t$ to denote time slices and write
$\mathbb I^-$ for $\mathbb I$ with its initial endpoint omitted if
finite. Unless otherwise specified, subsets of $Z$ carry the
restriction of $d_Z$.

Following \cite[Definition~7.8]{FLspace}, a tangent flow at
$z\in Z_{\mathbb I^-}$ is a pointed Gromov--Hausdorff limit of
\[
 \big(Z,r_j^{-1}d_Z,z,r_j^{-2}(\mathfrak t-\mathfrak t(z))\big),
 \qquad r_j\searrow0.
\]
Its restriction to nonpositive times is self-similar
\cite[Theorem~1.9]{FLspace}. This more general notion of tangent
flow also allows us to study the geometry after an interior singular
time, since the limit may contain points at positive times.

The parabolic symmetry rank of a tangent flow is the maximal dimension
of a Euclidean factor of its regular slice at time $-1$, with two
additional dimensions for a static cone \cite[Definition~8.7]{FLspace}.
Let $\mathcal S^j$ consist of the points of $\mathcal S$ at which
every tangent flow has parabolic symmetry rank at most $j$. Then
\[
 \mathcal S^0\subset\cdots\subset\mathcal S^{n-2}=\mathcal S,
 \qquad \mathrm{dim}_{\mathscr H}\mathcal S^j\leq j
\]
by \cite[Theorem~8.8]{FLspace} and \cite[Corollary~4.24]{FLsing}.
In particular, the top stratum
$\mathcal S^{n-2}\setminus\mathcal S^{n-3}$ has full
$\mathscr H^{n-2}_{d_Z}$-measure in $\mathcal S$. By
\cite[(1.2)]{FLsing}, each point of this stratum admits a tangent
flow whose slice at time $-1$ is isometric to
\[
 S^2\times\R^{n-2},\qquad
 \mathbb{RP}^2\times\R^{n-2}\qquad\text{or}\qquad
 (\R^4/\Gamma)\times\R^{n-4}.
\]
The first two models are shrinking cylinders. The last model is a
static cone, where $n\geq4$ and $\Gamma$ is a nontrivial finite
subgroup of $O(4)$ acting freely on $S^3$. Its $n-4$ Euclidean
factors and the time direction account for its parabolic symmetry
rank $n-2$. Moreover, when $n=4$, every point of
$\mathcal S^1\setminus\mathcal S^0$ admits a tangent flow which is a
round cylinder or a finite quotient thereof \cite[(1.3)]{FLsing}.

In this paper, we study singularities modeled on generalized cylinders
and their finite quotients. Let $(N^m,g_N)$ be a closed Einstein
manifold with $\Ric_{g_N}=g_N/2$, where $m\geq2$. For $d\geq1$
and $m+d=n$, denote by $\Cyl_N^d$ the spacetime completion of
the Ricci flow
\[
 \big(N^m\times\R^d,\,(-t)g_N+g_E\big),\qquad t<0.
\]
When $n=4$, the compact factor $N$ is necessarily a spherical space
form since $m\leq3$. For $n\geq5$, one may take
$N$ to be any closed positive Einstein manifold of dimension
$2\leq m\leq n-1$ after normalization, for instance
$S^2\times S^2$ with the product Einstein metric.

It is known that the tangent flow at a cylindrical singularity is
unique. For round cylinders and their smooth finite quotients in
noncollapsed Ricci flow limit spaces, see
\cite[Theorems~2.23 and~8.11]{FLunique}. One proof of uniqueness
uses the rigidity of the corresponding Ricci shrinker. Wang and the
author \cite{LiWang} proved the rigidity of $S^{n-1}\times\R$, and
Colding--Minicozzi \cite{CMrigidity} proved the rigidity of round
cylinders with an arbitrary number of Euclidean factors. Zhang and
the author \cite{LiZhang} proved rigidity and uniqueness of tangent
flows for generalized cylinders under stability and obstruction
assumptions on $N$. Fang and the author \cite{Rigidity} proved
rigidity whenever $N$ is rigid among compact Ricci shrinkers.
Bamler--Lai \cite{BamlerLai} gave another proof of uniqueness in
the round case.

Uniqueness alone gives no rate of convergence, and the diffeomorphisms
realizing the convergence at different scales may be unrelated. To
study the blow-up process quantitatively, we need to compare the
rescaled Ricci flows at all sufficiently small scales.
At the first singular time of a closed Ricci flow, Fang and the author proved
strong uniqueness for round cylinders and their finite quotients
\cite{FLunique}, and then for generalized cylinders under a spectral
condition and an obstruction of order three on $N$
\cite{FLgeneralized}. The author \cite{Generalized} subsequently
removed both assumptions on $N$. Strong uniqueness gives smooth
convergence of the modified Ricci flow to the cylinder in a single
time-independent embedding, with quantitative estimates on expanding
domains. For strong uniqueness in the asymptotically conical case,
see Yan, Zhang and the author \cite{LiYanZhang}.

How can we compare the axes of the cylinders at \emph{different}
singular points? For mean curvature flow, the strong uniqueness
theorem of Colding--Minicozzi \cite{CMunique} asserts that at a
multiplicity-one cylindrical singularity, even the direction of the
axis is independent of the sequence of rescalings. The axis may,
however, vary from point to point.

Since the flow lies in the ambient spacetime $\R^{n+1}\times\R$,
one can compare the graphical representations of the same hypersurface
over two nearby cylinders at a common earlier time. By this argument,
Colding--Minicozzi \cite[Proposition~3.5]{CMsing} established the
strong parabolic vanishing Reifenberg property and a modulus of
continuity for the axes on uniformly cylindrical subsets of the
singular set.

More precisely, let $E$ be such a subset with axes of dimension $j$.
Fix $X_0\in E$ and let $\pi$ denote the orthogonal projection onto
the axis of the tangent cylinder at $X_0$. It follows from the proof
of \cite[Theorem~1.20]{CMsing} that for every $\epsilon>0$ and all
$X,Y\in E$ sufficiently close to $X_0$,
\[
 (1-\epsilon)d_P(X,Y)\leq|\pi(X)-\pi(Y)|\leq d_P(X,Y),\qquad
 |t(X)-t(Y)|^{1/2}\leq\epsilon d_P(X,Y),
\]
where $d_P$ denotes the parabolic distance.

In Ricci flow, one needs an intrinsic analogue of the orthogonal
projection onto the axis of a cylinder.
In Alexandrov geometry, Burago--Gromov--Perelman \cite{BGP}
constructed local coordinates using distance functions to strainer
points. In the Cheeger--Gromoll splitting theorem \cite{CG}, the
Busemann function of a line gives the coordinate on the Euclidean
factor. Colding \cite{Colding} and Cheeger--Colding \cite{CC} used
harmonic replacements of normalized distance functions to distant
points. The Bochner formula yields the averaged $L^2$-Hessian
estimates needed in the almost splitting theorem.
The transformation theorem of Cheeger--Naber \cite{CheegerNaber}
allows one to recover the splitting property down to the singular
scale by a linear change of coordinates depending on the center and
the scale. Cheeger--Jiang--Naber \cite{CJN} used the nondegeneration of harmonic splitting maps to
prove rectifiability of the singular strata of noncollapsed Ricci
limit spaces.

The parabolic analogue is a heat flow map $\vec u=(u^1,\ldots,u^d)$.
Since $\partial_tu^\alpha=\Delta u^\alpha$ and the metric evolves by
the Ricci flow, the Ricci curvature terms cancel in the parabolic
Bochner formula. This gives the Bakry--\'Emery identity
\[
 (\partial_t-\Delta)|\nabla u^\alpha|^2=-2|\nabla^2u^\alpha|^2.
\]
Heat flow maps play an important role in Bamler's structure theory
for noncollapsed limits of Ricci flows. In particular, Bamler
\cite{Bamler} uses them as strong splitting maps to prove local
regularity theorems. For heat splitting maps in the Type~I case,
see Gianniotis~\cite{GianSplit}. Chow--Koirala
\cite[Theorem~7.10]{ChowKoirala} constructed a heat splitting map
at a comparable scale when the largest $d$ eigenvalues of the
Fisher endomorphism of the conjugate heat kernel are close to one.

On $\Cyl_N^d$ the Euclidean coordinates solve the heat equation and
induce an isometry from the time-zero slice onto $\R^d$. Can a
single heat flow map give almost isometric coordinates near a cylindrical
singularity? Small losses of gradient energy may accumulate over
many scales and cause the map to degenerate.

In \cite{FLsing}, Fang and the author proved an almost bi-Lipschitz
estimate for heat flow maps on cylindrical neck regions. More precisely,
under the assumptions of \cite[Proposition~5.16]{FLsing}, a single
heat flow map is bi-Lipschitz on the set of centers in a smaller ball
after removing a subset of arbitrarily small packing measure.
This estimate was used to prove horizontal parabolic rectifiability
of the round cylindrical strata and their quotient analogues
\cite[Theorem~1.2]{FLsing}.

Our first result applies to every closed positive Einstein manifold
$N$ as above. We obtain a single heat flow map with
arbitrarily small distortion on the whole stratum near each of its
points. More precisely, set
\[
 \mathcal S_N^d=\left\{x\in Z_{\mathbb I^-}:
   \text{some tangent flow at }x\text{ is isometric to }\Cyl_N^d\right\}.
\]
Here we use the notion of isometry in \cite[Definition~3.23]{FLspace}.

\begin{theorem}\label{thm:main}
For every $p\in\mathcal S_N^d$ there exists an $\R^d$-valued
limiting heat flow $\vec u$ with the following property. For every
$0<\epsilon<1$ there is $r=r_\epsilon>0$ such that for all
$x,y\in\mathcal S_N^d\cap B_Z(p,r)$,
\begin{equation}\label{eq:main-bilip}
 (1-\epsilon)d_Z(x,y)\leq|\vec u(x)-\vec u(y)|
                 \leq(1+\epsilon)d_Z(x,y)
\end{equation}
and
\begin{equation}\label{eq:main-time}
 |\mathfrak t(x)-\mathfrak t(y)|^{1/2}\leq\epsilon d_Z(x,y).
\end{equation}
Moreover,
\begin{equation}\label{eq:main-normalization}
 \vec u(p)=0,\qquad
 \lim_{\tau\searrow0}\int_{\mathcal R_{\mathfrak t(p)-\tau}}
 \langle\nabla u^a,\nabla u^b\rangle_{g^Z_{\mathfrak t(p)-\tau}}
 \,\dd\nu_{p;\mathfrak t(p)-\tau}=\delta_{ab}
 \qquad(1\leq a,b\leq d).
\end{equation}
\end{theorem}

We call such a map a \emph{canonical heat flow map} at $p$.
Here $\vec u$ is a limit of heat flow maps on the approximating closed
Ricci flows. The same map $\vec u$ works for every $0<\epsilon<1$.
Only the radius of the neighborhood depends on $\epsilon$.
Estimates \eqref{eq:main-bilip} and \eqref{eq:main-time} imply
horizontal parabolic rectifiability and local bounds for the
Minkowski content (Corollary~\ref{cor:intro-atlas}). For a
finite free quotient, the number of coordinates equals the dimension
of the subspace of $\R^d$ fixed by the group. If this dimension is
zero, the corresponding stratum is discrete
(Proposition~\ref{prop:finite-quotients}).

The proof of Theorem~\ref{thm:main} relies on a quantitative
estimate for heat flow maps that also applies to closed Ricci flows.
On a ball sufficiently close to
the cylinder of entropy $\Theta_N$, Theorem~\ref{thm:quantitative}
gives a heat flow map satisfying \eqref{eq:main-bilip} and
\eqref{eq:main-time} for any two points $x,y$ in the ball with
$s=d_Z(x,y)>0$ and
\[
 \mathfrak t(y)\geq\mathfrak t(x)-\delta s^2,\qquad
 \Nash_x(\delta s^2)\leq\Theta_N+\delta,
\]
where $\delta$ corresponds to the accuracy $\epsilon^2/2$.
For $x,y\in\mathcal S_N^d$, we may assume
$\mathfrak t(x)\leq\mathfrak t(y)$. Monotonicity of the pointed
Nash entropy gives $\Nash_x(\tau)\leq\Theta_N$ at every admissible
scale. Theorem~\ref{thm:quantitative}\textup{(i)} also implies
uniqueness of the tangent flow at every $p\in\mathcal S_N^d$.
Indeed, sufficient closeness to $\Cyl_N^d$ at one scale about $p$
guarantees the prescribed accuracy at every smaller scale.
To obtain a single map for all $\epsilon$, we fix the
accuracy in Theorem~\ref{thm:quantitative}, normalize the resulting
map at $p$ as in \eqref{eq:main-normalization} and apply
Lemma~\ref{lem:inner} at scale $s$.

The main issue is to control the gradients of the same heat flow map
$\vec u$ down to scale $s$ at every such center. We first recall
how this was done in \cite{FLsing}. Fix a center $x$ of a cylindrical
neck region. At each dyadic radius $r_j$, one chooses $d$ auxiliary
points $y_{j,1},\ldots,y_{j,d}$ which are strongly independent at $x$.
Using the conjugate heat kernels based at these points and at $x$,
one constructs a sharp $(d,\epsilon_j,r_j)$-splitting map $\vec v_j$
\cite[Theorem~4.12]{FLsing}. Subtracting a suitable linear combination
of the components of $\vec v_j$ from each component of $\vec u$,
one obtains Hessian decay for the remainder. For the original map
$\vec u$, this gives the estimate \cite[(4.13)]{FLsing}
\[
 H_{j+1}\leq\theta H_j+
 C\left(G_{r_j}(x)+\sum_{a=1}^d G_{r_j}(y_{j,a})\right),
 \qquad 0<\theta<1,
\]
where $H_j$ is the weighted integral of $|\nabla^2\vec u|^2$ over
the corresponding time interval and
\[
 G_r(y)=\left(\widetilde{\W}_y(r^2/40)-
                    \widetilde{\W}_y(40r^2)\right)^{1/2}
\]
is the square root of the drop in the modified pointed entropy.
Smallness of the sum of these errors over the dyadic scales yields
nondegeneration of $\vec u$ \cite[Theorems~4.14--4.16]{FLsing}.

The discrete \L ojasiewicz inequality controls $\sum_j G_{r_j}(y)$
over the scales of the neck at a \emph{fixed} point $y$. However,
the points $y_{j,a}$ may vary with $j$. In \cite{FLsing}, the
auxiliary points are chosen so that $G_{r_j}(y_{j,a})$ is bounded
by a constant times the average of $G_{r_j}$ over the centers in
$B_Z(x,r_j)$. One then integrates in $x$ against the packing measure
$\mu$. By Tonelli's theorem and the packing estimates, the integral
of the sum of these averages is bounded by a constant times
$\int\sum_j G_{r_j}(y)\,\dd\mu(y)$, where the sum is over the
corresponding scales at $y$. Chebyshev's inequality now gives
nondegeneration outside a set of small packing measure \cite[Proposition~5.1 and Claims~5.17--5.18]{FLsing}.

For generalized cylinders, we can dispense with the auxiliary points.
On a closed Ricci flow, fix $x^*=(x_0,t_0)$ and
let $\lambda_k(\tau)$ be the $k$-th positive eigenvalue of
$-\Delta_{f_\tau}$ for the metric $g_\tau=\tau^{-1}g(t_0-\tau)$
and the conjugate heat kernel based at $x^*$. By the Poincar\'e
inequality of Hein--Naber \cite{HeinNaber}, $\lambda_1(\tau)\geq1/2$.
On the cylinder the Euclidean coordinates span the $1/2$-eigenspace.
By \cite[Corollary~C.4]{FLspace}, if $\lambda_d(\tau)$ is close to
$1/2$, one can construct an almost splitting map at scale
$\sqrt{\tau/10}$. Here we need to control a given heat flow map over
a whole interval of scales. At the dyadic backward times
$\tau_j=2^{-j}\tau_0$, put
\[
 A_j=\bigl(\W_{x^*}(\tau_{j+1})-\W_{x^*}(\tau_j)\bigr)^{1/2},
 \qquad q_\ell(\tau)=1-\frac{1}{2\lambda_\ell(\tau)} .
\]
Under the hypotheses of Proposition~\ref{blk:uniform}, we can choose
$S$ and $\delta$ independently of $J$ so that
\[
 \sum_{j=0}^{J-1}\bigl(A_j+q_d(\tau_{j+1})\bigr)\leq\epsilon,
 \qquad \min_{1\leq j\leq J}q_{d+1}(\tau_j)\geq\frac1{2m}.
\]
We apply Proposition~\ref{blk:uniform} and Lemma~\ref{spec:endpoints}
with $\epsilon/2$ in each estimate. Both $A_j$ and $q_d(\tau_{j+1})$
are intrinsic to the Ricci flow based at $x^*$ and do not depend
on the choice of comparison charts.

Following \cite{Generalized}, we compare the rescaled metrics with
nearby products $G_b=g_b+g_E$. The compact factor may vary with the
scale, but $\nabla^2_{G_b}x^\alpha=0$ for every $b$. Applying the
weighted Bochner formula to cutoffs of the Euclidean coordinates,
we obtain an upper bound for $q_d$ involving the \emph{square}
of the weighted $H^1$-norm of the metric error. Indeed, the difference
of the two connections controls the Hessian of each coordinate,
which occurs quadratically in the Bochner formula. The lower bound
for $q_{d+1}$ follows from the spectral gap on the cylinder.

The eigenvalue estimate of Colding--Minicozzi \cite{CMspectral}
extends both bounds to the intervals between consecutive dyadic
times (Lemma~\ref{spec:interpolation}). Expanding each centered
component of $\vec u$ in eigenfunctions of $-\Delta_{f_\tau}$,
we use the summability of $q_d$ at the dyadic times to control
the first $d$ positive modes and the spectral gap to control the
higher modes.
Together with the parabolic Bochner formula, this controls the
variation of the weighted inner products of the gradients of
$\vec u$ over the entire interval of scales
(Proposition~\ref{spec:finite}).

The Hessian decay and nondegeneration estimates in
\cite[Theorems~4.14--4.16]{FLsing} hold more generally when the
comparison models are Ricci shrinker spaces splitting off an
$\R^k$-factor. For generalized cylinders, the quantitative estimates
underlying strong uniqueness allow us to establish nondegeneration
using only the pointed entropies and weighted eigenvalues at a
single center.

In Section~\ref{sec:heat} we rescale at the distance between the two
points. The entropy and time conditions
place both limiting points on the time-zero slice of the cylinder,
while the gradient estimates imply that the limiting heat flow map agrees
with the Euclidean coordinates up to a rigid motion. This proves
\eqref{eq:main-bilip}~and~\eqref{eq:main-time}.

We next turn to the curvature integral on a single time slice.
Under the Type~I assumption $|\Rm|\leq C/|t|$, Gianniotis
\cite{GianReg,Gian3} obtained uniform $L^p$-curvature estimates
for $0<p<1$ in all dimensions and the $L^1$-estimate in dimension
three. Gianniotis--Leskas \cite{GL} established the $L^1$-estimate
for Type~I Ricci flows in arbitrary dimensions.

Following \cite[Definition 2.10]{FLspace}, for a smooth Ricci flow
on an interval $I$ we define the curvature radius $r_{\Rm}(x^*)$
at $x^*=(x_0,t_0)\in M\times I$ to be the supremum of all $r>0$ such that
\[
 |\Rm|\le r^{-2}\quad\text{on}\quad
 B_{g(t_0)}(x_0,r)\times\big([t_0-r^2,t_0+r^2]\cap I\big).
\]
We use the convention $\infty^{-2}=0$.

For general closed Ricci flows, the uniform $L^{1-\epsilon}$-curvature
estimate on time slices follows from Bamler's quantitative
stratification theorem \cite[Theorem~2.25]{Bamler} and his volume
bound for time slices of $P^*$-balls \cite[Theorem~9.8]{BamlerEntropy}.
In \cite[Theorems~1.14 and~9.2]{FLspace}, Fang and the author
proved a uniform bound for the integral of $r_{\Rm}^{-2+2\epsilon}$
on each time slice for $0<\epsilon<1$. In dimension four, we proved
the endpoint estimate in \cite[Theorems~1.7 and~6.31]{FLsing}. The
proof uses packing estimates for a decomposition into cylindrical
neck regions, flat neck regions and regular balls. In the Riemannian
setting, Jiang--Naber \cite{JiangNaber} used a neck decomposition
to prove local $L^2$-curvature bounds under a two-sided Ricci
curvature bound and a lower volume bound.

For three-dimensional closed Ricci flows, the $L^1$-estimate follows
from the four-dimensional case by taking the product with a circle.
For three-dimensional singular Ricci flows, Kleiner--Lott
\cite[Theorem~1.1]{KL} proved that the scalar curvature belongs to
$L^p$ on each time slice for $0<p<1$. The author \cite[Theorem~1.4]{LiSlices}
proved a uniform $L^1$-bound for $r_{\Rm}^{-2}$ on the regular
part of the time slices.

Our second result gives the $L^1$-estimate in all dimensions.

\begin{theorem}\label{thm:global}
Let $(M^n,g(t))_{t\in[-T,0)}$ be a closed Ricci flow with $0<T<\infty$.
There exists a constant $C$ depending only on $n$, $g(-T)$ and $T$ such that
\begin{equation}\label{eq:global}
 \int_M |\Rm|\,\dV_{g(t)}
 \le \int_M r_{\Rm}^{-2}\,\dV_{g(t)}\le C
 \qquad\text{for all }t\in[-T,0).
\end{equation}
\end{theorem}

To prove Theorem~\ref{thm:global}, we first establish the local
estimate in Theorem~\ref{thm:local}. Even a volume bound of order
$s^2$ for $\{r_{\Rm}<s\}$ would give a logarithmic loss upon
integration. We therefore consider the measures $r_{\Rm}^{-2}\dV$
themselves. If the local estimate fails, there are sequences of balls
on single time slices for which the normalized curvature integrals
tend to infinity. Among these sequences we choose one with the
largest possible limiting lower bound for the pointed Nash entropy.

Rescaling to unit balls and normalizing the measures to have mass
one, we obtain a limit $\mu$ satisfying $\mu(B_Z(z,s))\leq Cs^{n-2}$
for $z\in\supp\mu$ and all small $s$. Thus $\supp\mu$ has Hausdorff
dimension at least $n-2$. By maximality, the pointed Nash entropy
is constant at all scales on $\supp\mu$, so that $\supp\mu$ lies in
the spine of a Ricci shrinker space. Since it lies
in a \emph{single time slice}, the regular part of the Ricci shrinker
splits off at least $n-2$ Euclidean factors. This excludes the static
flat cones, whose spines have dimension $n-4$ on each time slice.
By the codimension four estimate and the classification of
two-dimensional Ricci shrinkers, the remaining factor is $S^2$
or $\mathbb{RP}^2$, as the entropy excludes the Gaussian plane.

Let $\Theta$ be the entropy of this cylinder and fix a small
$\eta>0$. For each point $w^*$ of the unit ball on the approximating
time slice, let $q(w^*)$ be the largest $q\in(0,1)$ such that
$\Nash_{w^*}(q^2)=\Theta+\eta$. By the Vitali covering lemma, we
choose disjoint balls centered at $w_j^*$ of radii $a q_j$, where
$q_j=q(w_j^*)$, so that the concentric balls of radii $5a q_j$
cover the unit ball. For small $a>0$, the Lipschitz estimate for
the pointed Nash entropy and the choice of $\Theta$ give a uniform
bound for the normalized curvature integral on each larger ball.

Theorem~\ref{thm:quantitative} gives a single heat flow map $\vec u$
for all the centers $w_j^*$. If two Euclidean balls
$B_{\R^{n-2}}(\vec u(w_j^*),a q_j/5)$ intersect, the separation
estimate and the disjointness of the original balls bound the
distance between the two centers in the Ricci flow by a multiple of
the smaller radius. Spacetime volume comparison gives bounded overlap
of the Euclidean balls. As they lie in a ball of uniformly bounded
radius, we obtain $\sum_j q_j^{n-2}\leq C$. Summing the curvature
integrals over the covering yields a contradiction. This argument
avoids a neck decomposition. In forthcoming work, Fang and the author
extend the neck decomposition theorem of \cite[Theorem~6.9]{FLsing}
to all dimensions and use it to obtain the sharp local $O(s^4)$ bound
for the spacetime volume of $\{r_{\Rm}<s\}$.

In Corollary~\ref{cor:limit} we also obtain a local $L^1$-curvature
estimate on the regular part of every time slice of a noncollapsed
Ricci flow limit space.

Suppose now that zero is the first singular time of the closed
Ricci flow in Theorem~\ref{thm:global}. Let $(Z,d_Z,\mathfrak t)$
be the spacetime completion constructed in \cite[Section 9]{FLspace}.
With the extended distance $d_0^Z$ of \cite[(9.2)]{FLspace}, the
final slice $(Z_0,d_0^Z)$ is isometric to Bamler's asymptotic
boundary \cite[Lemma 9.1]{FLspace}. For $E\subset Z_0$, write
$|E|_0=|E\cap\mathcal R_0|_{g_0^Z}$. Set
$V(t)=|M|_t$ for $-T\le t<0$. By
\cite[Propositions 9.3 and 9.9]{FLspace},
\[
 V(0):=\lim_{t\nearrow0}V(t)=|\mathcal R_0|_0.
\]

\begin{corollary}\label{cor:first-singular}
Under the above assumptions, there exists a constant $C$ depending
only on $n$, $g(-T)$ and $T$ such that the following statements hold.
\begin{enumerate}[label=\textup{(\roman*)}]
\item For any $s,t\in[-T,0]$,
\[
 |V(t)-V(s)|\le C|t-s|.
\]
\item If $\mathcal R_0=\varnothing$, then for any $-T\le t<0$,
\[
 V(t)\le C|t|.
\]
\item As $\delta\searrow0$,
\[
 \bigl|\{y\in Z_0:d_0^Z(y,\mathcal S_0)<\delta\}\bigr|_0=o(\delta^2).
\]
\end{enumerate}
\end{corollary}

The three assertions improve \cite[Corollary~9.4, Proposition~9.5
and Theorem~9.10]{FLspace}, respectively. In particular, \textup{(i)}
extends the four-dimensional estimate in
\cite[Corollary~6.34]{FLsing} to arbitrary dimensions.
For three-dimensional singular Ricci flows, Kleiner--Lott
\cite[Theorem~1.2]{KL} proved that the volume function is locally
H\"older continuous. For compact K\"ahler--Ricci flows, \textup{(i)} and \textup{(ii)}
are well known. See, for instance, \cite[Section~3]{Tosatti}.

For a general closed Ricci flow, the volume evolution equation and
\eqref{eq:global} give $|V'(t)|\le C$ for $-T\le t<0$, proving
\textup{(i)}. If $\mathcal R_0=\varnothing$, then $V(0)=0$ and
\textup{(ii)} follows from \textup{(i)}.
The shrinking product $S^2\times\mathbb T^{n-2}$ shows that both
the exponent in \eqref{eq:global} and the rate in \textup{(ii)} are sharp.

For \textup{(iii)}, \eqref{eq:global} holds uniformly on the
approximating Ricci flows in \cite[Section 9]{FLspace}, since
restricting the time interval can only increase the curvature
radius. If $y_i^*\to y\in\mathcal R_0$ and $z_i^*\to z\in\mathcal S_0$,
then $r_{\Rm,i}(z_i^*)\to0$ and
$\limsup_i r_{\Rm,i}(y_i^*)\le C(n)d_Z(y,z)$ by
\cite[Proposition 3.19 and Lemma 7.5]{FLspace}.
Taking the infimum over $z\in\mathcal S_0$ and applying Fatou's lemma
together with smooth convergence on $\mathcal R_0$, we obtain
$\int_{\mathcal R_0}d_Z(y,\mathcal S_0)^{-2}\,\dV_{g_0^Z}(y)\le C$.
Since $d_Z\le d_0^Z$ on $Z_0$ by \cite[Lemma 6.4]{FLspace},
\textup{(iii)} follows by dominated convergence.

The paper is organized as follows. In Section~\ref{sec:prelim}, we
recall the basic properties of noncollapsed Ricci flow limit spaces
and generalized cylinders. In Section~\ref{sec:blocks}, we compare
the rescaled Ricci flows with nearby products at dyadic scales.
In Section~\ref{sec:spectrum}, we establish the spectral estimates
and control the variation of the gradients of a fixed heat flow map.
We prove Theorem~\ref{thm:main} and its extension to finite quotients
in Section~\ref{sec:heat}. Finally, in Section~\ref{sec:selection},
we apply Theorem~\ref{thm:quantitative} to prove Theorem~\ref{thm:global}
and its local version for noncollapsed Ricci flow limit spaces.

\subsection*{Acknowledgements}

The author is supported by the National Key Research and Development Program of China (Grant No.~2025YFA1018200), NSFC-12522105, and research funds from the University of Science and Technology of China and the Chinese Academy of Sciences.

\subsection*{AI declaration}

The main problems addressed in this paper were formulated by the
author in connection with his previous joint work with Fang
\cite{FLsing}. Theorem~\ref{thm:main} was partly motivated by
OpenAI's work \cite{OpenAI} on bi-Lipschitz coordinates at regular
points of noncollapsed $\mathrm{RCD}$ spaces. Inspired by this work,
the author realized that the exceptional set in the bi-Lipschitz
estimate of \cite[Proposition~5.16]{FLsing} could be avoided.
Fang and the author \cite[Theorem~1.7]{FLsing} proved the estimate
in Theorem~\ref{thm:global} for $n=4$. To treat the general case,
the author originally planned to extend the neck decomposition in
\cite{FLsing} to higher dimensions. In the course of several discussions
with the author, ChatGPT-6-Astra suggested a different approach,
which eventually led to the proofs of Theorems~\ref{thm:main}
and~\ref{thm:global} presented here.

ChatGPT-6-Astra was also used to assist with mathematical analysis,
drafting, revision and reference checking. The author takes full
responsibility for the mathematical content and correctness of this
paper.

\section{Ricci flow limit spaces and generalized cylinders}\label{sec:prelim}

\subsection*{The spacetime distance and convergence}
On a smooth Ricci flow $(M^n,g(t))_{t\in I}$ we write
$x^*=(x,t)\in M\times I$ for a spacetime point and $x\in M$
for its spatial component. We identify $M\times\{t\}$ with $M$ and
write $|\cdot|_t$ and $|\cdot|$ for the measures
$\dV_{g(t)}$ and $\dV_{g(t)}\,\dd t$, respectively. Points of a
Ricci flow limit space $Z$ are denoted by $x,y,z,\ldots$.

Fix $Y>0$ and $T\in(0,\infty]$. The class
$\mathcal M(n,Y,T)$ consists of closed Ricci flows
on $[-T,0]$, or on $(-\infty,0]$ if $T=\infty$, whose pointed Nash
entropies are bounded below by $-Y$ at every base point and admissible
backward scale \cite[Definitions 2.20 and 3.1]{FLspace}. Thus, if
$x^*=(x_0,t_0)$ and $t_0-\tau$ belongs to the flow domain, then
\[
 \mathcal N_{x^*}(\tau)=\int f_{x^*}(\cdot,t_0-\tau)\,\dd\nu_{x^*;t_0-\tau}
                         -\frac n2\geq-Y.
\]
We take $\sigma=1/100$ in \cite[Section 3]{FLspace}, as in
\cite[Section 2]{FLsing}. If $T<\infty$, set
\[
 \mathbb{I}^+=[-0.99T,0],\quad \mathbb{I}=[-0.98T,0],\quad \mathbb{I}^-=(-0.98T,0].
\]
For $T=\infty$, put $\mathbb{I}^+=\mathbb{I}=\mathbb{I}^-=(-\infty,0]$.

We restrict the distance of \cite[Definition 3.2]{FLspace} on
$M\times\mathbb I^+$ to $M\times\mathbb I$, retaining the comparison
times in $\mathbb I^+$. Write $d_{W_1}^s$ for the $1$-Wasserstein
distance with respect to $g(s)$. Set $\nu_{x^*;t_0}=\delta_{x_0}$ for $x^*=(x_0,t_0)$.
For $x^*,y^*\in M\times\mathbb{I}$ write
$t_+=\max\{\mathfrak t(x^*),\mathfrak t(y^*)\}$ and
$t_-=\min\{\mathfrak t(x^*),\mathfrak t(y^*)\}$. Their
spacetime distance is
\begin{equation}\label{eq:ambient-distance}
 d^*(x^*,y^*)=\inf_{-0.99T\leq s\leq t_-}
 \max\left\{\sqrt{t_+-s},\,
 d_{W_1}^{s}(\nu_{x^*;s},\nu_{y^*;s})\right\}.
\end{equation}
When $T=\infty$, the infimum is taken over all $s\le t_-$.

Let $(M_i^n,g_i(t))$ be a sequence of closed Ricci flows in
$\mathcal M(n,Y,T)$ with base points $p_i^*\in M_i\times\mathbb I$.
If $T=\infty$, assume that $\limsup_i\mathfrak t_i(p_i^*)>-\infty$.
By the weak compactness theorem of Fang and the author
\cite[Theorem 3.21]{FLspace}, after passing to a subsequence we have
\[
 (M_i\times\mathbb I,d_i^*,p_i^*,\mathfrak t_i)
 \xrightarrow{\mathrm{pGH}}(Z,d_Z,p,\mathfrak t).
\]
Such a pointed Gromov--Hausdorff limit is called a noncollapsed
Ricci flow limit space \cite[Definition 3.22]{FLspace}.

For $J\subset\mathbb I$ write
$Z_J=\mathfrak t^{-1}(J)$. Following
\cite[Definition~5.1 and (7.8)]{FLspace}, let $\mathcal R\subset Z$
be the regular set and $\mathcal S=Z_{\mathbb I^-}\setminus\mathcal R$
the singular set. We use the smooth Ricci flow spacetime structure on
$\mathcal R_{\mathbb I^-}$. Write $Z_t=\mathfrak t^{-1}(t)$ and
$B_Z(x,r)=\{y:d_Z(x,y)<r\}$. For $E\subset Z$, we write
$B_Z(E,r)=\{y:d_Z(y,E)<r\}$. Following \cite[Definition~5.32]{FLspace},
we write $|E|$ for the spacetime volume of $E\cap\mathcal R$.
For $E\subset Z_t$, we set $|E|_t=|E\cap\mathcal R_t|_{g_t^Z}$. By \eqref{eq:ambient-distance},
\begin{equation}\label{eq:parabolic-time}
 |\mathfrak t(x)-\mathfrak t(y)|\leq d_Z(x,y)^2.
\end{equation}

For $x\in Z$ and $s<\mathfrak t(x)$ in $\mathbb I$, the conjugate heat
kernel measure $\nu_{x;s}$ is a probability measure on $\mathcal R_s$,
even if $x$ is singular. We refer to \cite[Lemmas 5.16--5.17]{FLspace}
for the smooth convergence of the densities on compact regular subsets
and the reproduction formula.
In the smooth setting, $\dd\nu_{x^*;s}=(4\pi(t_0-s))^{-n/2}
e^{-f_{x^*}(\cdot,s)}\dd V_{g(s)}$ for $s<t_0$.
We denote the smooth spacetime balls by $B^*$.

Throughout this paper, we use the notion of $\epsilon$-closeness in
\cite[Definition 5.36]{FLspace} (see also \cite[Definition 2.13]{FLsing})
and the convention for $\widehat C^\infty$-convergence in
\cite[Notation 5.37]{FLspace}.

\subsection*{The two pointed entropies}

On a closed Ricci flow based at $x^*=(x_0,t_0)$ set
\[
 g_\tau=\tau^{-1}g(t_0-\tau),\qquad
 f_\tau=f_{x^*}(\cdot,t_0-\tau),\qquad
 \nu_\tau=\nu_{x^*;t_0-\tau}.
\]
Denote the soliton defect by
\[
 \Phi(g,f)=\frac12g-\Ric_g-\nabla_g^2 f,\qquad
 \Phi_\tau=\Phi(g_\tau,f_\tau).
\]
By Perelman's entropy formula \cite{Perelman} and the computation in
\cite[Section 2.2]{HeinNaber} (see also \cite[Section 5]{BamlerEntropy}),
we have
\begin{equation}\label{eq:entropy-evolution}
 \W_{x^*}(\tau)=\int_M\big(\Scal_{g_\tau}+|\nabla f_\tau|^2+
                    f_\tau-n\big)\,\dnu_\tau
         =\frac{\dd}{\dd\tau}\big(\tau\Nash_{x^*}(\tau)\big),\quad
 -\tau\W_{x^*}'(\tau)=2\|\Phi_\tau\|_{L^2(\nu_\tau)}^2.
\end{equation}
Here the pointwise norm of $\Phi_\tau$ is taken with respect to
$g_\tau$. In particular $\tau\Nash_{x^*}(\tau)$ is concave and
vanishes at zero.
Taking the slopes of its chords on $[0,\tau]$ and $[\tau,2\tau]$ yields
\begin{equation}\label{eq:chords}
 2\Nash_{x^*}(2\tau)-\Nash_{x^*}(\tau)
 \le\W_{x^*}(\tau)\le\Nash_{x^*}(\tau).
\end{equation}

On a noncollapsed Ricci flow limit space, the pointed Nash entropy
$\Nash_p(\tau)$ is defined for $\tau>0$ with
$\mathfrak t(p)-\tau\in\mathbb I^-$ and is nonincreasing in $\tau$
\cite[Definition 7.1 and Proposition 7.3]{FLspace}. In particular,
if a tangent flow at $p$ has entropy $\Theta$, then by
\cite[Lemma 7.2 and the proof of Proposition 7.9]{FLspace},
\begin{equation}\label{eq:limiting-N}
 \Nash_p(\tau)\le\lim_{a\searrow0}\Nash_p(a)=\Theta.
\end{equation}

\subsection*{The generalized cylindrical model}
Fix a closed manifold $(N^m,g_N)$ with
$\Ric_{g_N}=g_N/2$, where $m\geq2$, and an integer $d\geq1$. Set
$n=m+d$, $\bar M=N\times\R^d$, $\bar g=g_N+g_E$ and
\begin{equation}\label{eq:model-normalization}
 \Theta_N=\log|N|_{g_N}-\frac m2\log(4\pi e),\qquad
 \bar f=\frac m2+\Theta_N+\frac{|\vec x|^2}{4}.
\end{equation}
Here $\vec x=(x_1,\ldots,x_d)$ is the Euclidean coordinate vector.
For $R>0$, put $N_R:=N\times B_{\R^d}(0,R)$. The
normalized model measure is
\[
 \dd\bar\mu=(4\pi)^{-n/2}e^{-\bar f}\dd V_{\bar g}
 =\frac{\dd V_{g_N}}{|N|_{g_N}}
   (4\pi)^{-d/2}e^{-|\vec x|^2/4}\dd\vec x.
\]
The corresponding ancient Ricci flow $\mathcal C_N^d$ has
\begin{equation}\label{eq:model-cylinder}
 \bar g(t)=(-t)g_N+g_E,\qquad t<0.
\end{equation}
Its spacetime completion, with metric $d^*_{\mathcal C}$,
is denoted by $\overline{\mathcal C}_N^d$.
The time-zero slice is identified with $\R^d$. For
$\vec\zeta\in\R^d$ and $t<0$, we have
\[
\begin{gathered}
 \bar f_{\vec\zeta}(\vec x,t)
   =\frac m2+\Theta_N+\frac{|\vec x-\vec\zeta|^2}{4|t|},
 \qquad \Nash_{\vec\zeta}(|t|)=\Theta_N,\\[3pt]
 \dd\nu_{\vec\zeta;t}
 =(4\pi|t|)^{-n/2}e^{-\bar f_{\vec\zeta}(\vec x,t)}\,\dV_{\bar g(t)}
 =\frac{\dV_{g_N}}{|N|_{g_N}}
   (4\pi|t|)^{-d/2}e^{-|\vec x-\vec\zeta|^2/(4|t|)}\,\dd\vec x .
\end{gathered}
\]
Since the conjugate heat kernels have the same compact factor and
their Euclidean factors differ by translation, it follows as in
\cite[Example 3.6]{FLspace} and \cite[Lemma 2.26]{FLsing} that
\begin{equation}\label{eq:terminal-distance}
 d^*_{\mathcal C}(\vec\zeta,\vec\xi)=|\vec\zeta-\vec\xi|.
\end{equation}

Let $\Gamma\le\operatorname{Isom}(N,g_N)\times O(d)$ be a finite
group acting freely on $N\times\R^d$ by
$\gamma(y,\vec x)=(I_\gamma y,A_\gamma\vec x)$. Denote by
$\Cyl_{N,\Gamma}^d$ the spacetime completion of the quotient Ricci
flow, using the conjugate heat kernels on the quotient in
\eqref{eq:ambient-distance}. Its terminal points are parametrized by
$\R^d/\Gamma$, and the kernel based at $[\vec\zeta]$ is the
pushforward of the kernel based at $\vec\zeta$.

Both $\Cyl_N^d$ and $\Cyl_{N,\Gamma}^d$ are noncollapsed Ricci flow
limit spaces (see \cite[Section 2]{FLgeneralized} and the discussion
following \cite[(1.3)]{Generalized} for the product). Indeed, they
arise as tangent flows at time zero over the north pole of $S^d$
for $(-t)g_N+(1-2(d-1)t)g_{S^d(1)}$ and its quotient, respectively,
where $\Gamma$ acts on the sphere by $\operatorname{diag}(A_\gamma,1)$.
Freeness follows from the action on $N\times\{0\}$.
Since the terminal origin is singular, \cite[Proposition 7.7]{FLspace}
gives $\Theta_N<0$.

Following \cite[Definition 2.11]{FLgeneralized}, we say that
$p\in Z_{\mathbb I^-}$ is $(N,d,\delta,r)$-cylindrical if
$\mathfrak t(p)-\delta^{-1}r^2\in\mathbb I^-$ and
\[
 (Z,r^{-1}d_Z,p,r^{-2}(\mathfrak t-\mathfrak t(p)))
 \quad\text{is $\delta$-close to}\quad
 (\Cyl_N^d,d^*_{\mathcal C},o,t)
\]
over $[-\delta^{-1},\delta^{-1}]$, where $o$ is the terminal origin.

Under a common entropy bound, pointed Gromov--Hausdorff convergence
with the time functions to $\Cyl_N^d$ implies
$\widehat C^\infty$-convergence. For closed Ricci flows this follows
from \cite[Theorem 5.2 and the discussion following Notation 5.37]{FLspace}.
For a sequence of noncollapsed Ricci flow limit spaces, the assertion
follows by taking a diagonal sequence of approximating closed Ricci
flows.

\subsection*{Heat flow maps}

A heat flow map $\vU=(u^1,\cdots,u^d)$ satisfies
$\Box\vU=(\partial_t-\Delta)\vU=0$.
On a smooth Ricci flow we have
\begin{equation}\label{eq:smooth-bochner}
 (\partial_t-\Delta)\langle\nabla u^a,\nabla u^b\rangle
 =-2\langle\nabla^2u^a,\nabla^2u^b\rangle .
\end{equation}
In particular a global gradient bound persists on a closed Ricci flow.
If $|\nabla\vec u|\le C_0$ from time $t_{\rm in}$ onwards, then
for any two later points $x^*,y^*$ and $t_{\rm in}\le s\le t_-$,
reproduction and Kantorovich duality applied to unit linear
combinations give
\[
 |\vec u(x^*)-\vec u(y^*)|
 \le C_0 d_{W_1}^s(\nu_{x^*;s},\nu_{y^*;s}).
\]
If $t_+-t_{\rm in}>d^*(x^*,y^*)^2$, the comparison times approaching
the infimum in \eqref{eq:ambient-distance} can be chosen after
$t_{\rm in}$. Consequently
\begin{equation}\label{eq:heat-Lip}
 |\vec u(x^*)-\vec u(y^*)|\le C_0 d^*(x^*,y^*).
\end{equation}

We use the notion of limiting heat flow in \cite[Definition 4.13]{FLsing}.
For the limiting heat flow maps in Theorems~\ref{thm:main}
and~\ref{thm:quantitative}, the approximating heat flow maps and their
gradients are uniformly bounded. By \eqref{eq:heat-Lip} and the density of the regular part
\cite[Corollary 5.7]{FLspace}, the gradient bound gives a continuous
extension to the singular set, with $\vec u_i(x_i^*)\to\vec u(x)$
whenever $x_i^*\to x$. For every such $x$, we have
\begin{equation}\label{eq:reproduction}
 \vec u(x)=\int_{\mathcal R_s}\vec u(\cdot,s)\,\dd\nu_{x;s}
 \qquad (t_{\rm in}<s<\mathfrak t(x)).
\end{equation}
Indeed, since the maps are uniformly bounded and $\nu_{x;s}$ has
mass one, we can exhaust $\mathcal R_s$ by compact sets and pass
to the limit in the reproduction formula. See
\cite[Lemmas 5.16--5.17, Lemma 5.21 and Remark 5.22]{FLspace}.
For a general limiting heat flow, \cite[Definition 4.13]{FLsing}
alone does not imply \eqref{eq:reproduction} at singular points.

\section{Comparison near generalized cylindrical points}\label{sec:blocks}

\subsection*{Comparison with nearby products}

To control the gradients of a single heat flow map, we need to bound
the sum of the square roots of the entropy differences.
Let $x^*=(x_0,t_0)$ be a point of a closed Ricci flow. Fix $\tau_0>0$
and put $\tau_j=2^{-j}\tau_0$. We call
$[t_0-\tau_j,t_0-\tau_{j+1}]$ block $j$ and write
\[
 E_j=\Theta_N-\W_{x^*}(\tau_j),\qquad
 A_j=\bigl(\W_{x^*}(\tau_{j+1})-\W_{x^*}(\tau_j)\bigr)^{1/2}.
\]
By \eqref{eq:entropy-evolution}, $\sum_{j=0}^{J-1}A_j^2=E_0-E_J$.
For the sum of the $A_j$, Cauchy--Schwarz gives only
\[
 \sum_{j=0}^{J-1} A_j\leq\sqrt{J(E_0-E_J)},
\]
which need not be small for large $J$.

The compact factor may vary from one scale
to the next. Let
\[
 X_b=(G_b,f_b+|\vec x|^2/4),\qquad G_b=g_b+g_E,\qquad
 X_0=(\bar g,\bar f),
\]
be the family of normalized products in \cite[Lemma 2.7]{Generalized}.
Here $b$ varies near zero in the space $K_N$ of divergence-free
symmetric two-tensors on $N$ in the kernel of
$\Delta_N+2\operatorname{Rm}_N$. For every $b$ we have
\[
 \nabla^2_{G_b}x^\alpha=0,\qquad 1\leq\alpha\leq d .
\]
Thus we may compare the metric with a different product $G_b$ at
each scale, provided the parameters $b$ stay small and the squared
weighted $H^1$ errors are summable.

For $X=(g,f)$ put $\dd\mu_X=(4\pi)^{-n/2}e^{-f}\dd V_g$ and
denote by $\W(X)$ the integral in \eqref{eq:entropy-evolution}
with $(g_\tau,f_\tau,\nu_\tau)$ replaced by $(g,f,\mu_X)$.
We use $\bar g$ and its connection in the $C^k$ and $H^k(\bar\mu)$
norms, and $g$ in the norm of $\Phi(X)$. Comparison charts are
defined on neighborhoods of the closures of the indicated domains.

At backward time $\tau_{j+1}$, let $\iota_j^+$ be a comparison chart
on $N_{R_j}$. Write
\[
 (G_j^+,F_j^+)=(\iota_j^+)^*(g_{\tau_{j+1}},f_{\tau_{j+1}}),
 \qquad \mu_j^+=(\iota_j^+)^*\nu_{\tau_{j+1}} .
\]

\begin{proposition}[Comparison on a finite interval of scales]\label{blk:uniform}
Fix $(N,g_N)$, $d$, $Y$ and a sufficiently small $\epsilon_*>0$.
For any $L>1$ and $\epsilon>0$, there exist $S>L$ and $\delta>0$
with the following property.

Let $(M,g(t))$ be a closed Ricci flow with entropy bounded below by
$-Y$, defined on $[t_0-2\tau_0,t_0]$, and let $x^*=(x_0,t_0)$.
Suppose there is a comparison chart $\iota_0$ on $N_S$ such that
\[
 \|\iota_0^*(g_{\tau_0},f_{\tau_0})-(\bar g,\bar f)\|_{C^{100n}(N_S)}
 \leq\delta .
\]
Let $J\geq1$ be an integer satisfying
\[
 |\Theta_N-\W_{x^*}(\tau_0)|+|\Theta_N-\W_{x^*}(\tau_J)|\leq\delta .
\]
Then for $0\leq j<J$ there exist radii $R_j\geq L$, endpoint
charts $\iota_j^+$ on $N_{R_j}$ and parameters $b_{j+1}\in K_N$
with the following properties. We set $b_0=0$ and write
$\iota_{j+1}=\iota_j^+$ on $N_L$.
\begin{enumerate}[label=\textup{(\roman*)}]
\item At every dyadic time $\tau_j$, $0\leq j\leq J$, we have
\[
 \|\iota_j^*(g_{\tau_j},f_{\tau_j})-(\bar g,\bar f)\|_{C^{100n}(N_L)}
 \leq\epsilon .
\]
\item On each $N_{R_j}$, $0\leq j<J$, we have
\[
 \|(G_j^+,F_j^+)-(\bar g,\bar f)\|_{C^2(N_{R_j})}\leq\epsilon_* .
\]
\item The compact parameters and the square roots of the entropy differences satisfy
\begin{equation}\label{blk:local-sum}
 \max_{0\leq j\leq J}|b_j|+\sum_{j=0}^{J-1}A_j\leq\epsilon .
\end{equation}
\end{enumerate}
The choices of $S$ and $\delta$ are independent of $J$.
\end{proposition}

In the setting of \cite[(3.3)]{Generalized}, the pointed
$\W$-entropy increases to $\Theta_N$ as $\tau\searrow0$.
At a smooth base point the differences $E_j$ may change sign.

\subsection*{Comparison on a single block}

Write $e(b)=\W(X_b)$ for the entropy of the normalized product, so
$e(0)=\Theta_N$. As in \cite[Subsection 6.1]{Generalized}, take
$p=\min\{3/2,p_N\}$, where $p_N\in(1,2]$ satisfies
$|e(b)-e(0)|\leq C|\DD e(b)|^{p_N}$ near zero. Choose $p_1<p$
sufficiently close to $p$, put $p_2=p_1/p$ and
$p_4=(p_2+2-p_1)/2$, and take $p_3<p_2$ close enough to $p_2$ that
\begin{equation}\label{blk:exponents}
 0<p_4<p_3<p_2<1<p_1<p,\quad p_3>3/4,\quad
 p_3(p_1+p_4)>2,\quad p_2+p_1p_3>2 .
\end{equation}
For a prescribed small $\epsilon_*>0$, take the invariant balls
$B_{\mathrm{con}}\Subset B_{\mathrm{out}}$
about zero in $K_N$ and the constants $0<c_2<1/8$, $c_5>0$ and
$R_{\min}$ of \cite[Subsection 6.1]{Generalized}. The family $X_b$
is defined near $\overline{B_{\mathrm{out}}}$, and the estimates for
propagating the comparison are uniform for $b\in B_{\mathrm{con}}$.

Consider a closed Ricci flow with the entropy bound and time interval
of Proposition~\ref{blk:uniform}. Given $R_{j-1}$, put
$S_j=\sqrt{p_3}R_{j-1}$. We require the chart $\iota_j$ at $\tau_j$ to satisfy
\begin{equation}\label{blk:incoming}
 \boldsymbol{\epsilon}_j
 :=\|\iota_j^*(g_{\tau_j},f_{\tau_j})-X_{b_j}\|_{C^{100n}(N_{S_j})},
 \qquad
 \boldsymbol{\epsilon}_j+|\DD e(b_j)|\leq e^{-c_5S_j^2}.
\end{equation}
Starting with $\Delta_{-1}=e^{-c_2R_{-1}^2}$, set
\begin{equation}\label{blk:radius-recurrence}
 R_j^2=\min\left\{\frac32 R_{j-1}^2,
                    \frac{p_3}{c_2}\log\frac1{A_j}\right\},\qquad
 \Delta_j=e^{-c_2R_j^2}
   =\max\{\Delta_{j-1}^{3/2},A_j^{p_3}\}.
\end{equation}
We take $\log(1/0)=+\infty$. The first term in the minimum comes
from the propagation of the chart after rescaling. The second
depends on the entropy difference on the block.

\begin{lemma}[cf.\ \textup{\cite[Proposition 6.1]{Generalized}}]\label{blk:input}
Suppose $b_j\in B_{\mathrm{con}}$, $R_{j-1}\geq R_{\min}$ and
\eqref{blk:incoming} holds. If $A_j$ is sufficiently small, then
$R_j\geq R_{\min}$ and we can choose an endpoint chart $\iota_j^+$
on $N_{R_j}$ and a parameter $b_{j+1}\in B_{\mathrm{out}}$ such that
\[
 \|(G_j^+,F_j^+)-(\bar g,\bar f)\|_{C^2(N_{R_j})}\leq\epsilon_*,
 \qquad |E_{j+1}|\leq C\Delta_j^{p_1},
\]
\begin{equation}\label{blk:actual-defect}
 \|\Phi(G_j^+,F_j^+)\|_{L^2(N_{R_j},\mu_j^+)}\leq C A_j^{p_3},
 \qquad
 \|G_j^+-G_{b_{j+1}}\|_{H^1(N_{R_j},\bar\mu)}^2\leq C\Delta_j^{p_2}.
\end{equation}
The restriction $\iota_{j+1}=\iota_j^+|_{N_{S_{j+1}}}$ satisfies
\eqref{blk:incoming} at $j+1$. All constants and thresholds are
independent of $j$.
\end{lemma}

\begin{proof}
Rescale so that $t_0=0$ and $\tau_j=1$. Since the flow is defined on $[-2,0]$,
$\Scal\geq-n/2$ on $[-1,0]$ by the maximum principle. The Nash
entropy bound gives the probability and entropy tail estimates of
\cite[Lemma 3.1]{Generalized} at the smooth base point. We can
therefore propagate the metric and the actual conjugate heat kernel
from $-1$ to $-1/2$ by
\cite[Lemma 4.1 and Propositions 4.5 and 4.11]{Generalized}.

The spatial gauge of \cite[Proposition 5.2]{Generalized} puts the
metric in the weighted divergence-free slice and centers the auxiliary
probability. In \cite[(6.16)]{Generalized} the small nonnegative gap
at the beginning of the block bounds the entropy difference. Here,
for $j<J$ and $0\leq u\leq\log 2$,
\[
 0\leq A_j(u)^2:=\W_{x^*}(\tau_j e^{-u})-\W_{x^*}(\tau_j)
 \leq A_j^2\leq E_0-E_J .
\]
Smallness of $A_j$ suffices, since the term in \cite[(6.16)]{Generalized}
involving $A=A_j(u)$ is bounded by $C(1+\log(1/A))^Q A^\kappa$
for some $\kappa>0$, with value zero at $A=0$. The other terms are
controlled by \eqref{blk:incoming}.

We use the moving charts of \cite[Proposition 7.1]{Generalized}
to compare the compact parameters at successive scales. The evolution
identities \cite[(7.1)--(7.2)]{Generalized} hold since $\tau>0$.
The inclusions \cite[(6.11)--(6.14)]{Generalized} allow us to extend
the pair beyond $N_{R_j}$ and perform the next change of charts
inside $N_{R_j}$. In particular, \cite[(5.3) and Proposition 5.7, (5.21)]{Generalized}
give the $C^2$ bound and the first estimate in \eqref{blk:actual-defect}
on $N_{R_j}$.

To apply the stationary estimates, extend the pair to a complete
pair $X_j^c=(g_j^c,f_j^c)$ of mass one on $\bar M$ by
\cite[Lemmas 5.8--5.9]{Generalized}. On $N_{R_j}$ we have
\begin{equation}\label{blk:extension-match}
 g_j^c=G_j^+,\quad f_j^c=F_j^++\log Z_j,\quad
 \mu_{X_j^c}=Z_j^{-1}\mu_j^+,\quad |\log Z_j|\leq Ce^{-3R_j^2/16}.
\end{equation}
For the weighted divergence-free projection $\Pi_{\mathrm{sl}}$,
\cite[(5.25)]{Generalized} gives
\[
 \|\Phi(X_j^c)\|_{L^2(\mu_{X_j^c})}
 +\|(\Id-\Pi_{\mathrm{sl}})(g_j^c-\bar g)\|_{H^2(\bar\mu)}
 +\left|\int_{\bar M}\vec x\,\dd\mu_{X_j^c}\right|
 \leq C\Delta_j .
\]

The metric kernel in the weighted divergence-free slice is
$K_N\oplus K_+$, where $K_+$ consists of the modes of positive
Hermite degree \cite[Proposition 2.4]{Generalized},
\cite[Proposition 2.4]{Rigidity}. Before restricting the chart, set
$(b_{j+1},a_j)=\Pi_{K_N\oplus K_+}(g_j^c-\bar g)$ in $L^2(\bar\mu)$.

As in \cite[Subsection 6.1, Stage 8, and (7.11)--(7.14)]{Generalized},
$b_{j+1}\in B_{\mathrm{out}}$. Let $\hat X_{b_{j+1},a_j}$ be the
pair constructed in \cite[Proposition 2.9]{Generalized}.
Applying \cite[Theorem 2.14, (2.42)--(2.43)]{Generalized} to the
complete pair $X_j^c$, we obtain
\begin{equation}\label{blk:normal-form}
 |\W(X_j^c)-\Theta_N|\leq C\Delta_j^{p_1},\qquad
 |a_j|^2+|\DD e(b_{j+1})|
 +\|X_j^c-\hat X_{b_{j+1},a_j}\|_{H^2(\bar\mu)}
 \leq C\Delta_j^{p_2}.
\end{equation}
By \cite[Lemma 5.9 and the proof of Proposition 5.10]{Generalized},
\begin{equation}\label{blk:absolute-entropy}
 |E_{j+1}|\leq|\W(X_j^c)-\Theta_N|+Ce^{-3R_j^2/16}
 \leq C'\Delta_j^{p_1},
\end{equation}
since $c_2p_1<3/16$.

By \cite[(2.24)]{Generalized}, $\hat g_{b_{j+1},a_j}-G_{b_{j+1}}$
and its first derivative are bounded by $C|a_j|(1+|\vec x|)^Q$.
Since the polynomial is square integrable against $\bar\mu$,
the triangle inequality, \eqref{blk:extension-match} and
\eqref{blk:normal-form} give
\begin{equation}\label{blk:local-h1}
 \|G_j^+-G_{b_{j+1}}\|_{H^1(N_{R_j},\bar\mu)}^2
 \leq C\bigl(\Delta_j^{2p_2}+|a_j|^2\bigr)\leq C'\Delta_j^{p_2}.
\end{equation}
Finally, \cite[Theorem 5.11, (5.32), and Proposition 6.1]{Generalized}
give \eqref{blk:incoming} on $N_{S_{j+1}}$ with the actual potential.
\end{proof}

\subsection*{Summation and continuation}

We adapt \cite[Lemma 6.2]{Generalized} to the case where $E_j$ may
change sign.
For the absolute entropy estimate in the ancient case, see
\cite[proof of Theorem 8.7, immediately before (8.21)]{Generalized}.

\begin{lemma}\label{blk:summability}
Fix the exponents \eqref{blk:exponents} and $C_0>0$, and set
\[
 \vartheta=1-\frac{2-p_3p_4}{p_1p_3}\in(0,1).
\]
Let $J\geq1$, $0<\Delta_{-1}<1$, and suppose $A_j\geq0$ and the real
numbers $E_j$ satisfy, for $0\leq j<J$,
\[
 E_j-E_{j+1}=A_j^2,\qquad
 \Delta_j=\max\{\Delta_{j-1}^{3/2},A_j^{p_3}\},\qquad
 |E_{j+1}|\leq C_0\Delta_j^{p_1}.
\]
If $|E_0|+|E_J|+\Delta_{-1}$ is sufficiently small, then
\begin{equation}\label{blk:signed-sum}
 \sum_{j=0}^{J-1}\bigl(A_j^{p_4}+\Delta_j^{p_4}\bigr)
 \leq C\bigl(|E_0|^\vartheta+|E_J|^\vartheta+\Delta_{-1}^{p_4}\bigr).
\end{equation}
The constant and the smallness threshold are independent of $J$.
\end{lemma}

\begin{proof}
Put $G(s)=\operatorname{sgn}(s)|s|^\vartheta$. If
$\Delta_j=A_j^{p_3}$, then $A_j>0$ and
\[
 |E_j|+|E_{j+1}|\leq A_j^2+2C_0A_j^{p_1p_3}
 \leq C A_j^{p_1p_3}.
\]
The function $G$ is locally absolutely continuous. Thus even when the
interval contains zero we have
\[
 G(E_j)-G(E_{j+1})
 =\vartheta\int_{E_{j+1}}^{E_j}|s|^{\vartheta-1}\,\dd s
 \geq cA_j^{2-p_1p_3(1-\vartheta)}
 =cA_j^{p_3p_4}=c\Delta_j^{p_4}.
\]
All these differences are nonnegative, so their sum over the indicated
indices is at most $G(E_0)-G(E_J)$.

For every $j<J$ we have $A_j^2\leq E_0-E_J$. Thus the recurrence gives
\begin{equation}\label{blk:uniform-delta}
 \max_{-1\leq j<J}\Delta_j
 \leq\max\{\Delta_{-1},(E_0-E_J)^{p_3/2}\}.
\end{equation}
By smallness, at each remaining index
$\Delta_j^{p_4}=\Delta_{j-1}^{3p_4/2}\leq\Delta_{j-1}^{p_4}/2$.
Summing and absorbing gives the asserted bound on
$\sum_{j<J}\Delta_j^{p_4}$. Finally $A_j\leq A_j^{p_3}\leq\Delta_j$.
\end{proof}

\begin{proof}[Proof of Proposition~\ref{blk:uniform}]
Fix the constants of Lemma~\ref{blk:input} for the given $\epsilon_*$.
Put $S_0=S$, $R_{-1}=S/\sqrt{p_3}$, $b_0=0$ and
$e_*=|E_0|+|E_J|$. We choose $S$ large and then $\delta$ small.
Since $\DD e(0)=0$, taking $\delta\leq e^{-c_5S^2}$ gives
\eqref{blk:incoming} at $j=0$. Also $A_j^2\leq e_*\leq\delta$
on every block. It remains to keep $b_j$ in $B_{\mathrm{con}}$. A bound for $|\DD e(b_j)|$ alone
does not suffice, since the critical point $0$ of $e$ need not be
isolated.

We recall the localized metric pairings of
\cite[Subsection 6.1, Stage 7]{Generalized}. Let $\{e_\alpha\}$ be
an orthonormal basis of $K_N$ for the normalized volume on $N$,
extended constantly in the Euclidean directions. Choose a smooth
radial cutoff $\varphi$ supported in the Euclidean unit ball with
Gaussian integral one. Put
\[
 \mathcal O(G)_\alpha
 =\int_{N_1}\langle G-\bar g,\varphi e_\alpha\rangle_{\bar g}
       \,\dd\bar\mu .
\]
The projection of $g_b-g_N$ onto $K_N$ is $b$ by
\cite[Lemma 2.7]{Generalized}. Integrating first in the Euclidean
directions therefore gives $\mathcal O(G_b)=b$.

Suppose the comparison has been constructed on blocks
$0,\ldots,k-1$, where $1\leq k\leq J$. Denote by $G_j^-$ the
metric at the beginning of block $j$ after the spatial gauge.
By \cite[(7.18) and the proof of Proposition 7.6]{Generalized}, we have
\[
 \begin{aligned}
 |\mathcal O(G_j^+)-\mathcal O(G_j^-)|&
 \leq C(A_j^{p_4}+\Delta_{j-1}^{p_4}) &&(0\leq j<k),\\
 |\mathcal O(G_j^-)-\mathcal O(G_{j-1}^+)|&
 \leq C\Delta_{j-1}^{p_4} &&(1\leq j<k).
 \end{aligned}
\]
Indeed, in the moving chart the metric evolves by $2\Phi+\mathcal
L_ZG$. Differentiating the pairings bounds their variation by the
integral of the $L^2$ norm of the defect and the $H^1$ norm of the
chart velocity $Z$. At a change of charts only the latter occurs.
The bounds in \cite[Propositions 7.1 and 7.5]{Generalized} use the
entropy difference on the block and the available radii, so these
estimates are independent of the sign of $E_j$.

Since $E_J\leq E_k\leq E_0$, we have $|E_0|+|E_k|\leq2e_*$.
By \eqref{blk:absolute-entropy} we can apply
Lemma~\ref{blk:summability} to blocks $0,\ldots,k-1$. Summing
the preceding bounds over the $k$ blocks and the $k-1$ intervening
changes of charts gives
\[
 |\mathcal O(G_{k-1}^+)-\mathcal O(G_0^-)|
 \leq C(e_*^\vartheta+\Delta_{-1}^{p_4}).
\]
By \eqref{blk:incoming} on the restricted endpoint chart,
$|\mathcal O(G_{k-1}^+)-b_k|\leq Ce^{-c_5S_k^2}$. Thus, before
any change of charts at this endpoint, we have
\begin{equation}\label{blk:parameter-bound}
 |b_k|\leq|\mathcal O(G_0^-)|
 +C\bigl(e_*^\vartheta+\Delta_{-1}^{p_4}+e^{-c_5S_k^2}\bigr).
\end{equation}
Choose $\eta\in(0,\epsilon/2)$ so small that $|b|\leq\eta$ implies
$b\in B_{\mathrm{con}}$ and
$\|X_b-X_0\|_{C^{100n}(N_L)}\leq\epsilon/2$.
By \eqref{blk:uniform-delta},
\[
 e^{-c_2 R_j^2}\leq
 \max\{e^{-c_2 S^2/p_3},\delta^{p_3/2}\}
 \qquad(-1\leq j<k).
\]
Since $S_j=\sqrt{p_3}R_{j-1}$, taking $S$ large and then $\delta$
small gives $S_j\geq L$ and $e^{-c_5S_j^2}\leq\epsilon/2$ for
$0\leq j\leq k$. With the same choices, \eqref{blk:parameter-bound}
gives $|b_k|\leq|\mathcal O(G_0^-)|+\eta/2$.
For fixed $S$, the first gauge depends continuously on the initial
pair and is the identity at $X_0$. Decreasing $\delta$ further gives
$|\mathcal O(G_0^-)|\leq\eta/2$. Hence $|b_k|\leq\eta$ before the
next gauge change. This excludes a first exit from $B_{\mathrm{con}}$
and proves continuation through block $J-1$.

Now \eqref{blk:incoming} and the choice of $\eta$ give
\textup{(i)} on $N_L$. Lemma~\ref{blk:input} gives \textup{(ii)}
on $N_{R_j}$, where $R_j=S_{j+1}/\sqrt{p_3}\geq L$.
Applying \eqref{blk:signed-sum} to all $J$ blocks and using
$\Delta_{-1}=e^{-c_2 S^2/p_3}$, we obtain
\begin{equation}\label{blk:total-bound}
 \sum_{j=0}^{J-1}\bigl(A_j^{p_4}+\Delta_j^{p_4}\bigr)
 \leq C\bigl(|E_0|^\vartheta+|E_J|^\vartheta+e^{-cS^2}\bigr).
\end{equation}
Since $A_j\leq A_j^{p_4}$, choosing $S$ large and then $\delta$
small gives $\sum_{j=0}^{J-1}A_j\leq\epsilon/2$. All these choices are independent of $J$.
Together with $|b_j|\leq\eta$, this proves \textup{(iii)}.
\end{proof}

\begin{corollary}\label{blk:sequence}
Fix $\epsilon_*$ as in Proposition~\ref{blk:uniform}. Let
$(M_i,g_i(t),x_i^*)$ be pointed closed Ricci flows with entropy
bounded below by $-Y$, defined on $[t_i-2\tau_0,t_i]$, where
$x_i^*=(x_i,t_i)$ and $\tau_0=\tau_0(i)>0$. Suppose the normalized
pairs at $\tau_0$ converge to $(\bar g,\bar f)$ in $C^{100n}$ on
every compact subset of $\bar M$ in comparison charts. Let
$J_i\geq1$ be integers, possibly unbounded, such that
\[
 \W_{x_i^*}(\tau_0)\longrightarrow\Theta_N,\qquad
 \W_{x_i^*}(\tau_{J_i})\longrightarrow\Theta_N .
\]
Then the charts and parameters can be chosen so that
\begin{equation}\label{blk:sequence-bounds}
 \min_{0\leq j<J_i}R_j\longrightarrow\infty,\qquad
 \max_{0\leq j\leq J_i}|b_j|+\sum_{j=0}^{J_i-1}A_j
 \longrightarrow0 .
\end{equation}
The normalized pairs at $\tau_j$, $0\leq j\leq J_i$, converge to
$(\bar g,\bar f)$ in $C^{100n}$ on each fixed compact set, uniformly
in $j$. The $C^2$ comparison in Proposition~\ref{blk:uniform}\textup{(ii)}
holds on each $N_{R_j}$.
\end{corollary}
\begin{proof}
For each integer $\ell\geq2$, take $L=\ell$ and $\epsilon=1/\ell$
in Proposition~\ref{blk:uniform}. The resulting $S$ and $\delta$
are independent of $J_i$, so the hypotheses hold for all sufficiently
large $i$ by the assumed convergence. Let $\ell$ tend to infinity
sufficiently slowly with $i$.
\end{proof}

\section{Weighted eigenvalues and variation of the gradients}\label{sec:spectrum}

A fixed heat flow map may lose gradient energy as the scale decreases.
We estimate this loss using the Poincar\'e inequality and the spectrum
of the weighted Laplacian associated with the conjugate heat kernel.
The deviations of the first $d$ positive eigenvalues from $1/2$
are summable, and the spectral gap controls the contribution of
the remaining eigenfunctions. The estimates from
Section~\ref{sec:blocks} apply at dyadic scales. We first obtain the
spectral bounds at these scales and then extend them to the intervening
intervals by heat evolution.

\subsection*{Axial test functions}

Let $(M^n,g,f)$ be a closed weighted manifold with
probability measure $\dd\nu=(4\pi)^{-n/2}e^{-f}\dd V_g$ and weighted
Laplacian $\Delta_f=\Delta_g-\langle\nabla f,\nabla\cdot\rangle$. Write
$\lambda_i(-\Delta_f)$ for the positive eigenvalues of $-\Delta_f$,
counted with multiplicity, and put $\Phi=\Phi(g,f)$.

The next lemma follows essentially from the proof of
\cite[Proposition~C.5]{FLspace}.

\begin{lemma}\label{vf:bochner}
Let $v_1,\ldots,v_d$ be smooth functions on $M$. For
$\alpha=(\alpha_1,\ldots,\alpha_d)\in\R^d$, set
$v_\alpha=\sum_{i=1}^d\alpha_i v_i$. Suppose there are $c_0>0$ and
$B\geq0$ such that for every $\alpha\in\R^d$,
\begin{align}
 \int_M|\nabla v_\alpha|^2\,\dd\nu
     &\geq c_0|\alpha|^2,\label{vf:energy-lower}\\
 \int_M|\nabla^2v_\alpha|^2\,\dd\nu
  +\int_M|\Phi|\,|\nabla v_\alpha|^2\,\dd\nu
     &\leq B|\alpha|^2.\label{vf:bochner-error}
\end{align}
Then
\begin{equation}\label{vf:bochner-conclusion}
 \lambda_d(-\Delta_f)\leq\frac12+c_0^{-1}B.
\end{equation}
\end{lemma}
\begin{proof}
Subtract the mean from each $v_i$, keeping the same notation. By \eqref{vf:energy-lower} the
resulting functions span a $d$-dimensional subspace. Integration by
parts and Cauchy--Schwarz give
\[
 \left(\int_M|\nabla v_\alpha|^2\,\dd\nu\right)^2
 \leq\left(\int_M v_\alpha^2\,\dd\nu\right)
       \left(\int_M(\Delta_f v_\alpha)^2\,\dd\nu\right).
\]
The min--max principle therefore gives
\begin{equation}\label{vf:squared-quotient}
 \lambda_d(-\Delta_f)\leq
 \sup_{\alpha\ne0}
 \frac{\|\Delta_fv_\alpha\|_{L^2(\nu)}^2}
      {\int_M|\nabla v_\alpha|^2\,\dd\nu}.
\end{equation}
The integrated weighted Bochner identity gives
\begin{equation}\label{vf:bochner-identity}
 \int_M(\Delta_fv)^2\,\dd\nu
 =\frac12\int_M|\nabla v|^2\,\dd\nu
  +\int_M|\nabla^2v|^2\,\dd\nu
  -\int_M\Phi(\nabla v,\nabla v)\,\dd\nu.
\end{equation}
By \eqref{vf:energy-lower} and \eqref{vf:bochner-error}, the quotient
in \eqref{vf:squared-quotient} is at most $1/2+c_0^{-1}B$.
\end{proof}

We apply Lemma~\ref{vf:bochner} to cutoffs of the Euclidean
coordinates on $N_L$. The $C^2$ and $H^1$ norms below are taken
with respect to $\bar g$.

\begin{lemma}\label{vf:spectral}
Fix $0<c_*<1/4$. There are $\epsilon_*>0$, $L_*>0$ and $C<\infty$
depending only on $c_*$ and the model with the following property.
Let $(M,g,f)$ be as above and let $\iota:N_L\to M$ be a
smooth embedding, where $L\geq L_*$. Write
$(G,F)=\iota^*(g,f)$ and $\mu=\iota^*\nu$. Suppose
\begin{equation}\label{vf:local-comparison}
 \|(G,F)-(\bar g,\bar f)\|_{C^2(N_L)}\leq\epsilon_* .
\end{equation}
Then for any product metric $P=h+g_E$ with $h$ in a fixed
small $C^1$-neighborhood of $g_N$ on $N$, we have
\begin{equation}\label{vf:spectral-conclusion}
 \lambda_d(-\Delta_f)\leq\frac12+C\left(
 \|G-P\|_{H^1(N_L,\bar\mu)}^2+
 \|\Phi(G,F)\|_{L^2(N_L,\mu)}+e^{-c_*L^2}\right).
\end{equation}
\end{lemma}
\begin{proof}
By \eqref{vf:local-comparison}, $G$ is uniformly equivalent to
$\bar g$ on $N_L$ and
\begin{equation}\label{vf:measure-comparison}
 C^{-1}\leq\frac{\dd\mu}{\dd\bar\mu}
 =e^{-(F-\bar f)}\sqrt{\det(\bar g^{-1}G)}\leq C .
\end{equation}
For every such product $P$ we have $\nabla_P^2 x^a=0$.
Taking the difference of the two connections gives
\[
 |\nabla_G^2 x^a|\leq C|\nabla_P(G-P)|
 \leq C\bigl(|\bar\nabla(G-P)|+|G-P|\bigr).
\]
Hence, by \eqref{vf:measure-comparison},
\begin{equation}\label{vf:coordinate-hessian}
 \int_{N_L}|\nabla_G^2(\alpha\cdot\vec x)|^2\,\dd\mu
 \leq C\|G-P\|_{H^1(N_L,\bar\mu)}^2|\alpha|^2 .
\end{equation}

Fix $2\sqrt{c_*}<\rho<1$ and a smooth radial cutoff $\chi$ supported
in $B_{\R^d}(0,1)$ and equal to one on $B_{\R^d}(0,\rho)$. Transfer
$v_\alpha=\chi(\vec x/L)\,\alpha\cdot\vec x$ to $M$ by $\iota$ and
extend it by zero. Then $|\nabla v_\alpha|\leq C|\alpha|$.
The terms in $\nabla^2v_\alpha$ involving derivatives of the cutoff
are bounded by $C|\alpha|$ and supported where $|\vec x|\geq\rho L$.
Since $\rho^2/4>c_*$, the Gaussian tail estimate and
\eqref{vf:coordinate-hessian} give
\begin{equation}\label{vf:cutoff-hessian}
 \int_M|\nabla^2v_\alpha|^2\,\dd\nu
 \leq C\left(\|G-P\|_{H^1(N_L,\bar\mu)}^2+e^{-c_*L^2}\right)|\alpha|^2.
\end{equation}
On $N_1$ the cutoff is one for large $L$. Thus
\eqref{vf:measure-comparison} gives \eqref{vf:energy-lower}, while
the gradient bound gives
\[
 \int_M|\Phi|\,|\nabla v_\alpha|^2\,\dd\nu
 \leq C\|\Phi(G,F)\|_{L^2(N_L,\mu)}|\alpha|^2.
\]
Lemma~\ref{vf:bochner} now proves \eqref{vf:spectral-conclusion}.
\end{proof}

\subsection*{The spectral gap on the comparison slices}

Return to a closed Ricci flow based at $x^*=(x_0,t_0)$.
Let $\lambda_k(\tau)$ denote the $k$-th positive eigenvalue of
$-\Delta_{f_\tau}$ for the normalized metric $g_\tau$. Thus
$\lambda_k(\tau)$ is $\tau$ times the corresponding eigenvalue for
$g(t_0-\tau)$. Set
\begin{equation}\label{spec:ratio}
 q_k(\tau)=1-\frac{1}{2\lambda_k(\tau)} .
\end{equation}
By the Poincar\'e inequality of Hein--Naber
\cite{HeinNaber}, $\lambda_1(\tau)\geq1/2$ and
$0\leq q_k(\tau)<1$.

For $\tau_0>0$ with $[t_0-\tau_0,t_0]$ in the time interval
of the flow, write
\[
 \tau_j=2^{-j}\tau_0,\qquad
 A_j=\bigl(\W_{x^*}(\tau_{j+1})-\W_{x^*}(\tau_j)\bigr)^{1/2}.
\]

\begin{lemma}[Summability of the eigenvalue errors]\label{spec:endpoints}
Fix $(N,g_N)$, $d$ and $Y$ as in Proposition~\ref{blk:uniform}.
For any $\epsilon>0$ there exist $S>1$ and $\delta>0$ such that,
under the hypotheses of Proposition~\ref{blk:uniform} with these
$S$ and $\delta$, we have
\begin{equation}\label{spec:endpoint-bounds}
 \sum_{j=0}^{J-1}q_d(\tau_{j+1})\leq\epsilon,\qquad
 \min_{1\leq j\leq J}q_{d+1}(\tau_j)\geq\frac1{2m}.
\end{equation}
The choices of $S$ and $\delta$ are independent of $J$.
\end{lemma}
\begin{proof}
We use the charts constructed in the proof of
Proposition~\ref{blk:uniform}, choosing $\epsilon_*$ sufficiently
small and the comparison radii sufficiently large. Apply
Lemma~\ref{vf:spectral} in $\iota_j^+$ with $P=G_{b_{j+1}}$,
$L=R_j$ and $c_*=1/8$. By \eqref{spec:ratio} and
\eqref{blk:actual-defect},
\begin{equation}\label{vf:block-eigenvalue}
 q_d(\tau_{j+1})\leq 2\left(\lambda_d(\tau_{j+1})-\frac12\right)
 \leq C\bigl(A_j^{p_3}+\Delta_j^{p_2}+e^{-R_j^2/8}\bigr)
 \leq C'\Delta_j^{p_2}.
\end{equation}
Indeed, by \eqref{blk:radius-recurrence} and $c_2<1/8$, both
$A_j^{p_3}$ and $e^{-R_j^2/8}$ are bounded by
$\Delta_j=e^{-c_2R_j^2}\leq\Delta_j^{p_2}$.
Since $p_4<p_2$, summing \eqref{vf:block-eigenvalue} and applying
\eqref{blk:total-bound} give the first estimate in
\eqref{spec:endpoint-bounds} for $S$ large and then $\delta$ small.

We also obtain the following bound in terms of the entropy differences.
Put $\beta=p_2p_3\in(1/2,1)$. By \eqref{blk:uniform-delta} we may
assume $\Delta_{j-1}^{p_2/2}\leq1/2$. Hence
\eqref{blk:radius-recurrence} and summation give
\[
 \Delta_j^{p_2}\leq\frac12\Delta_{j-1}^{p_2}+A_j^\beta,\qquad
 \sum_{j=0}^{J-1}q_d(\tau_{j+1})
 \leq C\left(e^{-cS^2}+\sum_{j=0}^{J-1}A_j^\beta\right).
\]
Here \eqref{blk:total-bound} controls $\sum_j A_j^\beta$ since
$A_j^\beta\leq\Delta_j^{p_2}\leq\Delta_j^{p_4}$.

On the model, the Gaussian eigenvalues are the nonnegative
half-integers, with the linear functions spanning the $1/2$-eigenspace.
On $N$, the integrated Bochner identity, $\Ric_{g_N}=g_N/2$
and ${|\nabla^2 w|^2\geq(\Delta w)^2/m}$ give
$\lambda_1(-\Delta_{g_N})\geq m/(2(m-1))$.
Thus the $1/2$-eigenspace on the product has dimension $d$ and the
next eigenvalue is
\[
 \min\{1,\lambda_1(-\Delta_{g_N})\}\geq \frac{m}{2(m-1)}.
\]

We claim that $q_{d+1}\geq1/(2m)$ if $(g_\tau,f_\tau)$ is
sufficiently close to $(\bar g,\bar f)$ in $C^2$ on a sufficiently
large $N_L$.
Otherwise, by \eqref{spec:ratio}, we obtain a sequence of
normalized slices with errors tending to zero, $L\to\infty$, and $d+1$
orthonormal mean-zero eigenfunctions with eigenvalues at most
$m/(2m-1)$. For each such eigenfunction $w$
and every measurable set $U$ with $0<\nu_\tau(U)<1$, we have
\begin{equation}\label{spec:tails}
 \left(\int_U w^2\,\dd\nu_\tau\right)\log\frac{1}{\nu_\tau(U)}
 -\log 2\leq \int w^2\log w^2\,\dd\nu_\tau
 \leq 4\int|\nabla w|^2\,\dd\nu_\tau .
\end{equation}
The second inequality follows from the logarithmic Sobolev inequality
of Hein--Naber \cite{HeinNaber}.

To prove the first inequality, set $a=\int_U w^2\,\dd\nu_\tau$ and
$b=\nu_\tau(U)$. Since $\int w^2\,\dd\nu_\tau=1$, the averages of $w^2$
over $U$ and $M\setminus U$ are $a/b$ and $(1-a)/(1-b)$, respectively.
Applying Jensen's inequality to $s\log s$ with respect to the
normalized restrictions of $\nu_\tau$ to these two sets gives
\[
 \int_U w^2\log w^2\,\dd\nu_\tau\geq a\log\frac ab,\qquad
 \int_{M\setminus U} w^2\log w^2\,\dd\nu_\tau
 \geq (1-a)\log\frac{1-a}{1-b}.
\]
Adding the two inequalities, we obtain
\[
 \int w^2\log w^2\,\dd\nu_\tau
 \geq a\log\frac ab+(1-a)\log\frac{1-a}{1-b}
 \geq a\log\frac1b-\log2,
\]
where we used $a\log a+(1-a)\log(1-a)\geq-\log2$ with $0\log0=0$.

The comparison measures converge on compact subsets of the model
to $\bar\mu$, whose mass is one. Taking $U$ to be the complement of
a large compact comparison region in \eqref{spec:tails} gives uniformly
small $L^2$ tails along the sequence. By local Rellich
compactness and a diagonal argument the limits are $d+1$ orthonormal
mean-zero functions on the product. Lower semicontinuity of the
Dirichlet integral for every linear combination gives a Rayleigh
quotient at most $m/(2m-1)$ on their span. This contradicts the model
spectrum. Thus a sufficiently accurate comparison on a large
fixed domain suffices for the gap. Proposition~\ref{blk:uniform}\textup{(i)}
gives this comparison at every $\tau_j$, $1\leq j\leq J$.
\end{proof}

\subsection*{Interpolation between consecutive scales}

The upper bound for $q_d$ and the lower bound for $q_{d+1}$ on each
interval will follow from the estimates at opposite endpoints.
The following monotonicity formula is the eigenvalue estimate
of Colding--Minicozzi \cite{CMspectral} written in terms of
\eqref{spec:ratio} and the backward time $\tau$. See also
\cite[Lemma~C.2 and Proposition~C.3]{FLspace}. We give a direct
proof using the reciprocal Rayleigh quotient.

\begin{lemma}\label{spec:interpolation}
On a closed Ricci flow, for every $k\geq1$ the function
$\tau q_k(\tau)$ is nondecreasing in the backward time $\tau$.
\end{lemma}
\begin{proof}
Fix $0<a<b$. If $a\leq bq_k(b)$, then
$a q_k(a)<a\leq bq_k(b)$. Suppose $a>bq_k(b)$.
At time $t_0-b$, take the span of the first $k$ orthonormal mean-zero
eigenfunctions. Evolve its elements by the heat equation to time $t_0-a$.
For any such solution $u$ put
\[
 I(\tau)=\int u(\cdot,t_0-\tau)^2\,\dd\nu_\tau,\qquad
 J(\tau)=\int|\nabla u|_{g(t_0-\tau)}^2\,\dd\nu_\tau .
\]
The mean remains zero. Conjugate integration and
\eqref{eq:smooth-bochner} give $I'=2J$ and $J'\geq0$. For nonzero
initial data, $bJ(b)/I(b)\leq\lambda_k(b)$. Therefore
\[
 I(a)\geq I(b)-2(b-a)J(b)
     \geq 2\bigl(a-bq_k(b)\bigr)J(b)
      \geq 2\bigl(a-bq_k(b)\bigr)J(a).
\]
Since $J(b)>0$, we have $I(a)>0$, so the evolved space still has
dimension $k$. The min--max principle gives
$\lambda_k(a)\leq a/[2(a-bq_k(b))]$, which proves the assertion.
\end{proof}

In the following estimates $d$ denotes the number of components
of the heat flow map, and $m$ enters only through the spectral gap.
Suppose $J\geq2$ and $q_{d+1}(\tau_j)\geq1/(2m)$ for $1\leq j\leq J$.
For $0\leq j\leq J-2$ and $\tau\in \mathcal I_{j+1}=[\tau_{j+2},\tau_{j+1}]$,
Lemma~\ref{spec:interpolation} gives
\begin{equation}\label{spec:interior-bounds}
 q_d(\tau)\leq 2q_d(\tau_{j+1}),\qquad
 q_{d+1}(\tau)\geq\frac12 q_{d+1}(\tau_{j+2})\geq\frac1{4m}.
\end{equation}
In particular, for $k>d$ we have
\begin{equation}\label{spec:strict}
 \frac1{\lambda_k(\tau)}\leq 2-\gamma,\qquad \gamma=\frac1{2m}.
\end{equation}

\subsection*{Variation of the gradients}

For a heat flow map $\vec{u}=(u^1,\ldots,u^d)$ on $[t_0-\tau_1,t_0]$ set
\begin{equation}\label{spec:gram}
 J_{\vec{u}}(\tau)_{ab}
 =\int\langle\nabla u^a,\nabla u^b\rangle_{g(t_0-\tau)}\,\dd\nu_\tau .
\end{equation}
We use the operator norm for matrices and sum the squared Hessian
norms over the components of $\vec{u}$.

\begin{proposition}\label{spec:finite}
Suppose $J\geq2$ and $q_{d+1}(\tau_j)\geq1/(2m)$ for
$1\leq j\leq J$.
Let $\vec{u}$ be a heat flow map on $[t_0-\tau_1,t_0]$ with
$|\nabla\vec{u}|_{g(t)}\leq C_0$. If
\[
 \sup_{\tau_2\leq\tau\leq \tau_1}\|J_{\vec{u}}(\tau)-\Id\|\leq\eta,
\]
then
\begin{equation}\label{spec:conclusion}
 \sup_{\tau_J\leq\tau\leq \tau_1}\|J_{\vec{u}}(\tau)-\Id\|
 +\int_{\tau_J}^{\tau_1}\int|\nabla^2\vec{u}|_{g(t_0-\tau)}^2\,
       \dd\nu_\tau\,\dd\tau
 \leq C\left(\eta+\sum_{j=0}^{J-1}\bigl(A_j+q_d(\tau_{j+1})\bigr)\right).
\end{equation}
Here $C$ depends only on $C_0$, $d$ and $m$.
\end{proposition}

\begin{proof}
For a unit vector $\xi\in\R^d$ put $u_\xi=\xi\cdot\vec{u}$ and
\[
 v=\frac{u_\xi(\cdot,t_0-\tau)-u_\xi(x^*)}{\sqrt{\tau}},\qquad
 I=\int v^2\,\dd\nu_\tau,\qquad J_\xi=\int|\nabla v|^2\,\dd\nu_\tau,
 \qquad H=\int|\nabla^2v|^2\,\dd\nu_\tau .
\]
Here the covariant derivative and Hessian of $v$, as well as their
pointwise norms, are taken with respect to $g_\tau$. In particular,
\[
 J_\xi=\xi^{\mathsf T}J_{\vec{u}}\xi,\qquad
 H=\tau\int|\nabla^2 u_\xi|_{g(t_0-\tau)}^2\,\dd\nu_\tau.
\]
Set $D:=J_\xi-I/2$. Since $\int v\,\dd\nu_\tau=0$ by the
reproduction formula, the Poincar\'e inequality gives $D\geq0$.
Conjugate integration of
\eqref{eq:smooth-bochner} gives $\tau J_\xi'=2H$. Applying the same
argument to $(u_\xi-u_\xi(x^*))^2$ gives $(\tau I)'=2J_\xi$. Thus
\begin{equation}\label{spec:evolution}
 \tau J_\xi'=2H,\qquad \tau I'=2D,\qquad \tau D'=2H-D.
\end{equation}

We next show that $D\leq(2-\gamma)H$ up to a summable error.
Fix $\tau\in \mathcal I_{j+1}$ and expand
$v=\sum_{k\geq1}c_k\phi_k$ in an orthonormal eigenbasis of
$-\Delta_{f_\tau}$. Suppressing $\tau$ in the eigenvalues, we have
\[
 \mathcal B(v):=\int(\Delta_{f_\tau}v)^2\,\dd\nu_\tau-\frac12 J_\xi
 =\sum_{k\geq1}\lambda_k^2q_k c_k^2 .
\]
Using \eqref{spec:interior-bounds} on the first $d$ terms and
\eqref{spec:strict} on the others gives
\[
 D=\sum_{k\geq1}\lambda_k q_k c_k^2
 \leq q_d J_\xi+(2-\gamma)\mathcal B(v).
\]
By \eqref{vf:bochner-identity} and $|\nabla v|_{g_\tau}\leq C_0$,
\[
 \mathcal B(v)=H-\int\Phi_\tau(\nabla v,\nabla v)\,\dd\nu_\tau
 \leq H+C_0^2\|\Phi_\tau\|_{L^2(\nu_\tau)} .
\]
Put $\eta_*(\tau)=q_d(\tau_{j+1})+\|\Phi_\tau\|_{L^2(\nu_\tau)}$
for $\tau_{j+2}<\tau\leq\tau_{j+1}$. By \eqref{spec:interior-bounds}
and $J_\xi\leq C_0^2$, we obtain for almost every
$\tau\in[\tau_J,\tau_1]$
\begin{equation}\label{spec:key}
 D\leq(2-\gamma)H+C\eta_*(\tau),\qquad
 \tau D'\geq\gamma H-C\eta_*(\tau).
\end{equation}

By \eqref{eq:entropy-evolution}, we have
\[
 2\int_{\tau_{j+2}}^{\tau_{j+1}}\|\Phi_\tau\|_{L^2(\nu_\tau)}^2
          \frac{\dd\tau}{\tau}
 =\W_{x^*}(\tau_{j+2})-\W_{x^*}(\tau_{j+1})=A_{j+1}^2 .
\]
By Cauchy--Schwarz on each interval,
\begin{equation}\label{spec:sum}
 P:=\int_{\tau_J}^{\tau_1}\eta_*(\tau)\frac{\dd\tau}{\tau}
 \leq \sum_{j=0}^{J-2}\left((\log 2)q_d(\tau_{j+1})+
              \sqrt{\frac{\log 2}{2}}\,A_{j+1}\right).
\end{equation}
Integrating the second inequality in \eqref{spec:key} from $\tau_J$
to $\tau\in[\tau_2,\tau_1]$ and using \eqref{spec:evolution}, we obtain
\[
 \frac{\gamma}{2}\bigl(J_\xi(\tau)-J_\xi(\tau_J)\bigr)
 \leq D(\tau)-D(\tau_J)+CP\leq D(\tau)+CP.
\]
By the first inequality in \eqref{spec:key} and the hypothesis,
\[
 \int_{\tau_2}^{\tau_1}D(\tau)\frac{\dd\tau}{\tau}
 \leq\frac{2-\gamma}{2}\bigl(J_\xi(\tau_1)-J_\xi(\tau_2)\bigr)+CP
 \leq 2\eta+CP.
\]
Averaging the bound for $J_\xi(\tau)-J_\xi(\tau_J)$ with respect to
$\dd\tau/(\tau\log 2)$ and using $J_\xi(\tau)\geq J_\xi(\tau_2)$
gives $J_\xi(\tau_2)-J_\xi(\tau_J)\leq C(\eta+P)$.
By monotonicity, the hypothesis and \eqref{spec:sum}, this gives
the matrix bound in \eqref{spec:conclusion} as $\xi$ varies.
Summing the first identity in \eqref{spec:evolution} over an orthonormal
basis of $\R^d$ proves the Hessian bound.
\end{proof}

\begin{remark}[Round cylinders]\label{rem:round}
When $N=S^m$, the spectral estimates needed to apply
Proposition~\ref{spec:finite} can be obtained directly from
\cite{FLunique}.
Include one extra dyadic interval at each end by extending
$\tau_j=2^{-j}\tau_0$ to $j=-1,J+1$ and defining $A_{-1},A_J$
as above. Consider a closed Ricci flow on $[t_0-10\tau_{-1},t_0]$
with entropy bounded below by $-Y$. Write $W=\W_{x^*}$. Suppose
$x^*$ is sufficiently cylindrical at every scale $\sqrt\tau$ for
$\tau\in[\tau_{J+1},\tau_{-1}]$ and $W(\tau_{J+1})-W(\tau_{-1})$
is sufficiently small.

For $\tau_J\leq\tau\leq\tau_0$, set
\[
 D(\tau)=W(\tau/2)-W(2\tau)=e^{-\mathbf r_E^2/4}.
\]
The difference is positive by Perelman's equality case, since
the flow is smooth at $t_0$. Fix $1/2<\beta<1$ and choose $\sigma>0$
and $a$ so that $\sqrt\beta<a<1-3\sigma$. By
\cite[Lemma~2.27 and Definition~5.1(A)]{FLunique}, cylindricality
at $\sqrt\tau$ gives a sufficiently large comparison radius
$\mathbf r_A$ for $(M,g_\tau,f_\tau)$.
By \cite[Definition~6.9 and Theorem~6.24]{FLunique},
$\mathbf r_A\geq(1-3\sigma)\mathbf r_E$. Take the comparison of
radius $L=a\mathbf r_E$ and put $R=\sqrt\beta\,\mathbf r_E$.
Since $4\bar f=|\vec x|^2+O(1)$ and $a^2>\beta$, the comparison
domain contains $N_R$, where the errors in the metric and potential
and their first two derivatives are bounded by
$e^{\bar f/4-L^2/16}\leq Ce^{-(a^2-\beta)\mathbf r_E^2/16}$.
Squaring and integrating the bound for the pulled-back metric $G$
gives
\[
 \|G-\bar g\|_{H^1(N_R,\bar\mu)}^2
 \leq Ce^{-L^2/8}\int_{\bar M}e^{\bar f/2}\,\dd\bar\mu
 \leq Ce^{-L^2/8}.
\]
Since $e^{-R^2/8}=D(\tau)^{\beta/2}$, Lemma~\ref{vf:spectral}
on $N_R$ with $P=\bar g$ and $c_*=1/8$ gives
\[
 q_d(\tau)\leq C\bigl(D(\tau)^{\beta/2}
                     +\|\Phi_\tau\|_{L^2(\nu_\tau)}\bigr).
\]
For $\tau\in[\tau_{j+1},\tau_j]$, $0\leq j<J$, monotonicity gives
$D(\tau)\leq A_{j-1}^2+A_j^2+A_{j+1}^2$. By
\eqref{eq:entropy-evolution} and Cauchy--Schwarz,
\[
 \int_{\tau_{j+1}}^{\tau_j}\|\Phi_\tau\|_{L^2(\nu_\tau)}
             \frac{\dd\tau}{\tau}\leq\sqrt{\frac{\log 2}{2}}\,A_j .
\]
Hence Lemma~\ref{spec:interpolation} gives
\[
 q_d(\tau_{j+1})\leq\frac{2}{\log 2}
    \int_{\tau_{j+1}}^{\tau_j}q_d(\tau)\frac{\dd\tau}{\tau}
 \leq C\bigl(A_{j-1}^\beta+A_j^\beta+A_{j+1}^\beta\bigr).
\]
After normalizing $\tau_0=1$, we apply
\cite[Corollary~6.28]{FLunique} on $[\tau_{J+1},\tau_0]$ with
$\alpha=\beta/2>1/4$. Since $A_j\leq A_j^\beta$ for $A_j\leq1$, we obtain
\[
 \sum_{j=0}^{J-1}\bigl(A_j+q_d(\tau_{j+1})\bigr)
 \leq C\sum_{j=-1}^J A_j^\beta\leq\epsilon
\]
for any prescribed $\epsilon>0$ by choosing the cylindricality
parameter and the entropy difference sufficiently small, independently
of $J$. The comparison on a large fixed domain gives
$q_{d+1}(\tau_j)\geq1/(2m)$ for $1\leq j\leq J$
as in the proof of Lemma~\ref{spec:endpoints}.
\end{remark}

\section{Heat coordinates near generalized cylinders}\label{sec:heat}

In this section we prove Theorem~\ref{thm:main} and its extension
to finite quotients. We first establish a quantitative estimate for a
single heat flow map on a ball, with the range of scales at each
center determined by the pointed Nash entropy.

\begin{theorem}\label{thm:quantitative}
Fix $(N,g_N)$, $d$, $Y$ and $0<\epsilon<1/2$. There are
$\delta\in(0,\epsilon)$ and $C=C(N,g_N,d,Y)$ with the following
property. Suppose $p$ is $(N,d,\delta,r)$-cylindrical in a noncollapsed
Ricci flow limit space with entropy bounded below by $-Y$. There
exists an $\R^d$-valued limiting heat flow $\vec u$ whose domain
contains $B_Z(p,r)$. It satisfies
\begin{equation}\label{eq:quant-Lip}
 |\vec u(x)-\vec u(y)|\le C d_Z(x,y)\qquad (x,y\in B_Z(p,r)).
\end{equation}
For this map the following assertions hold simultaneously for all
$x\in B_Z(p,r)$ and $0<s\le2r$ satisfying
\begin{equation}\label{eq:pinch}
 \Nash_x(\delta s^2)\le\Theta_N+\delta.
\end{equation}
\begin{enumerate}[label=\textup{(\roman*)}]
\item $x$ is $(N,d,\epsilon,s)$-cylindrical.
\item For every $y\in B_Z(p,r)$ with $d_Z(x,y)=s$ and
$\mathfrak t(y)\ge\mathfrak t(x)-\delta s^2$,
\begin{equation}\label{eq:pair}
 (1-\epsilon)s\le|\vec u(x)-\vec u(y)|\le(1+\epsilon)s,\qquad
 |\mathfrak t(y)-\mathfrak t(x)|\le\epsilon s^2.
\end{equation}
\end{enumerate}
On a closed Ricci flow with the same entropy bound, the assertions
hold for a smooth heat flow map $\vec u$. In this case we write
$p^*,x^*,y^*$ for the spacetime points and use $B^*$ and $d^*$.
\end{theorem}

\subsection*{Heat flow maps on a sequence converging to a cylinder}

Consider a sequence of closed Ricci flows with pointed Nash entropy
bounded below by $-Y$. After translating the base times to zero,
suppose that each closed Ricci flow is defined at least on
$[-T_i,0]$, where $T_i\to\infty$, and that the pointed spacetimes
based at $p_i^*$ converge to $\Cyl_N^d$ based at $o$. By
\cite[Theorem 5.2, Corollary 5.20 and Remark 5.22]{FLspace}, we may
use the smooth product structure and conjugate heat kernels
of \eqref{eq:model-cylinder} on the negative-time part of the model.

\begin{lemma}\label{lem:outer}
After passing to a subsequence there exist $S_i\to\infty$ and heat flow maps $\vec u_i$, defined from time $-S_i$ to the final time of each
flow, with
\[
 |\nabla\vec u_i|\le C,\qquad
 \vec u_i\longrightarrow\vec x
\]
smoothly on compact subsets of the regular past. Moreover,
$\vec u_i(y_i^*)\to\vec y$ whenever $y_i^*$ converges to the
terminal point $\vec y$. Given any $b_i\to\infty$, we may
assume $S_i\le b_i$ and $\sup|\vec u_i|\le b_i$.
\end{lemma}
\begin{proof}
Fix $S>10$ and $L>1$. At time $-S$ take
$\chi(|\vec x|/L)\vec x$ on the model, where $\chi$ is a smooth
cutoff equal to one on $[0,1]$ and zero on $[2,\infty)$. Transfer
this map to the closed Ricci flows through the convergence charts, extend
it by zero and evolve by heat. For large $i$ the gradients of the
initial data are bounded independently of $S,L$. Equation
\eqref{eq:smooth-bochner} preserves this bound and the maximum
principle gives $|\vec u|\le 2L$.

At fixed $S,L$, convergence of the conjugate kernels on the compact
support of the initial map identifies the limit at later negative
times. Interior estimates give local smooth convergence. Since the
initial data are independent of the compact factor, the heat
equation on the cylinder reduces to the Euclidean heat equation.
Letting $L\to\infty$
gives the axial coordinates smoothly on compact sets away from the
initial slice. Now let $S\to\infty$ and choose a diagonal sequence,
increasing $S,L$ sufficiently slowly for the bounds involving $b_i$.

On any fixed bounded spacetime ball the initial times are eventually
early enough for \eqref{eq:heat-Lip} to apply to every pair of points.
Approximating a terminal point by points in the regular past and
using this Lipschitz bound gives the asserted convergence there.
\end{proof}

\begin{lemma}\label{lem:inner}
Let $\vec u_i$ be any heat flow maps with the domains,
uniform gradient bound and convergence properties stated in
Lemma~\ref{lem:outer}. Let $x_i^*$ be points at
bounded spacetime distance from $p_i^*$ and let $s_i>0$ tend to
zero. Suppose
\begin{equation}\label{eq:inner-N}
 \Nash_{x_i^*}(c s_i^2)\longrightarrow\Theta_N
 \qquad\text{for every fixed }c>0,
\end{equation}
and suppose that $x_i^*$ converges in the original sequence to a
terminal point of $\Cyl_N^d$. After recentering at $x_i^*$ and
rescaling distances by $s_i^{-1}$, the pointed flows converge to
$\Cyl_N^d$ based at $o$. Along a subsequence, in these rescalings,
\begin{equation}\label{eq:inner-map}
 \frac{\vec u_i-\vec u_i(x_i^*)}{s_i}\longrightarrow Q\vec x
 \qquad\text{for some }Q\in O(d),
\end{equation}
smoothly on compact subsets of the regular past. If $y_i^*$ converges
to a terminal point $\vec y$ in the rescaled flows, then
$s_i^{-1}(\vec u_i(y_i^*)-\vec u_i(x_i^*))\to Q\vec y$.
\end{lemma}
\begin{proof}
Write $x_i^*=(x_i,t_i)$ and $\tau=t_i-t$. Translate the axis of the
limiting cylinder so that $x_i^*\to o$. Choose an integer $k_i$ so that
\[
 \tau_0=2^{k_i}s_i^2\in[1,2),\qquad \tau_{k_i}=s_i^2.
\]
By smooth convergence of the metrics and based potentials for
$1\leq\tau\leq2$ and self-similarity of the cylinder, the normalized
pairs at $\tau_0$ converge to $(\bar g,\bar f)$ on compact sets.
By \eqref{eq:inner-N} we can choose integers $\ell_i\to\infty$
sufficiently slowly that, for $J_i=k_i+\ell_i$,
\[
 \Nash_{x_i^*}(\tau_{J_i})\longrightarrow\Theta_N,\qquad
 \tau_{J_i}=2^{-\ell_i}s_i^2 .
\]
Since $\Nash_{x_i^*}(4)\to\Theta_N$ by \cite[Lemma~7.2]{FLspace},
monotonicity gives uniform convergence to $\Theta_N$ on
$[\tau_{J_i},4]$. Applying \eqref{eq:chords} at $\tau_0$ and
$\tau_{J_i}$ gives
$\W_{x_i^*}(\tau_0),\W_{x_i^*}(\tau_{J_i})\to\Theta_N$.

Corollary~\ref{blk:sequence} gives the comparison charts at the
dyadic times and $\sum_{j=0}^{J_i-1}A_j=o(1)$. Applying
Lemma~\ref{spec:endpoints} with arbitrarily small fixed tolerance,
we obtain $q_{d+1}(\tau_j)\geq1/(2m)$ for $1\leq j\leq J_i$
and all large $i$, and
\begin{equation}\label{eq:inner-sum}
 \sum_{j=0}^{J_i-1}\bigl(A_j+q_d(\tau_{j+1})\bigr)=o(1).
\end{equation}

Since $\tau_{k_i}=s_i^2$, after rescaling about $x_i^*$ by $s_i^{-1}$
the comparison charts give $C^{100n}$-convergence of the metric and
potential at time $-1$ to $(\bar g,\bar f)$ on compact subsets of $\bar M$.

Let $Z'$ be any pointed limit of these rescalings
\cite[Theorem~3.21 and Remark~3.24]{FLspace}. By \eqref{eq:inner-N}
and \cite[Lemmas~3.14 and~7.2]{FLspace}, the pointed Nash entropy
of $Z'$ equals $\Theta_N$ at every scale. Thus $Z'$ is a Ricci
shrinker space. We argue as in the proofs of \cite[Lemma~5.5]{FLsing} and
\cite[Proposition~8.5]{Generalized}. For each fixed large $L$, the
images of $N_L$ at time $-1$ have bounded diameter and conjugate heat
mass greater than $1/2$, so they stay at bounded spacetime distance
from the base point. By two-sided pseudolocality and smooth convergence
\cite[Theorems~2.23 and~5.2]{FLspace}, the comparison charts induce
a local isometry
\[
 (\bar M,\bar g)\longrightarrow(\mathcal R'_{-1},g')
\]
preserving the based potential. Since $\bar M$ is complete and
$\mathcal R'_{-1}$ is connected, this is a covering. Both weighted
measures have mass one, so the covering has degree one.

By self-similarity, the negative-time part of $Z'$ is isometric to
the shrinking product (see \cite[Theorem~2.18]{Bamler} and
\cite[Theorems~4.27 and~7.19]{FLspace}). The volume growth of
the slice at time $-1$ is of order $R^d$ with $d<n$, so
\cite[Theorem~7.25]{FLspace} excludes positive times. Taking the
spacetime completion gives $Z'=\Cyl_N^d$, with the based potential
fixing the origin $o$.

Returning to the original Ricci flows, we consider $J_{\vec u_i}$
based at $x_i^*$.
For each fixed $\tau>0$, smooth convergence of the maps on compact
sets, the uniform gradient bound and convergence of the kernel mass
give $J_{\vec u_i}(\tau)\to\Id$. By monotonicity of each quadratic
form this convergence is uniform on $[1/4,1]$, which contains
$[\tau_2,\tau_1]$. Applying Proposition~\ref{spec:finite} with
$J=J_i$ and using \eqref{eq:inner-sum} and $\tau_1\geq1/2$, we obtain
\begin{equation}\label{eq:inner-gram}
 \sup_{\tau_{J_i}\le\tau\le1/2}\|J_{\vec u_i}(\tau)-\Id\|
 +\int_{\tau_{J_i}}^{1/2}\int|\nabla^2\vec u_i|^2_{g_i(t_i-\tau)}
                  \,\dd\nu_\tau\,\dd\tau=o(1).
\end{equation}
In particular this holds on $[a_1s_i^2,a_2s_i^2]$ for any fixed
$0<a_1<a_2<\infty$, for all sufficiently large $i$.

In the rescaled flows the maps on the left of \eqref{eq:inner-map}
vanish at the base point and have a uniform spacetime Lipschitz
bound on every fixed bounded ball by \eqref{eq:heat-Lip}.
They are therefore locally bounded. Interior estimates give a
smoothly convergent subsequence on compact subsets of the past.
In \eqref{eq:inner-gram}, replacing $g_i$ by $s_i^{-2}g_i$ and
$\vec u_i$ by $\vec u_i/s_i$ multiplies the squared Hessian norm
by $s_i^2$ and the time differential by $s_i^{-2}$. Thus the
Hessian integral is unchanged.
Positivity of the limiting kernel implies that each limiting
component has zero Hessian. It is constant on the compact factor
and affine in $\vec x$. The heat equation makes the coefficients
independent of time. By the Lipschitz estimate and density of the
regular past, convergence extends to terminal values and the
constant term is zero. Finally, passing to the limit in
\eqref{eq:inner-gram} at $\tau=s_i^2$ gives $QQ^{\mathsf T}=\Id$ by the
gradient bound and convergence of the kernel mass. This proves
\eqref{eq:inner-map}.
\end{proof}

\subsection*{The separation estimate}

\begin{proof}[Proof of Theorem~\ref{thm:quantitative}]
We first consider closed Ricci flows. By rescaling and translating
time we may assume $r=1$ and $\mathfrak t(p^*)=0$. We take
$\delta<1/10$ and require in addition that $\vec u$ be defined
from time $-10$ to the final time, with $|\vec u|\le\delta^{-1}$
and $|\nabla\vec u|\le C$.

If this fails, take a sequence of counterexamples with $\delta_i\searrow0$.
The pointed closed Ricci flows converge to $\Cyl_N^d$ in the
$\widehat C^\infty$ sense and hence in the pointed Gromov--Hausdorff
sense with the time functions. Apply Lemma~\ref{lem:outer} with
$b_i=\delta_i^{-1}$. The resulting maps $\vec u_i$ satisfy the
required bounds from time $-10$ onwards and \eqref{eq:quant-Lip}
on $B_i^*(p_i^*,1)$ by \eqref{eq:heat-Lip}. Thus for each $i$
there exist $x_i^*\in B_i^*(p_i^*,1)$ and $0<s_i\le2$ satisfying
\eqref{eq:pinch} for which (i) or (ii) fails. In the latter case
choose a corresponding $y_i^*$. Passing to a subsequence, we may
assume that the same assertion fails, $x_i^*\to x_\infty$ and
$s_i\to s\in[0,2]$.

For every fixed $c>0$, \cite[Lemma 7.2]{FLspace} and monotonicity give
\[
 \Nash_{x_\infty}(c)=\lim_i\Nash_{x_i^*}(c)
 \le\limsup_i\Nash_{x_i^*}(\delta_i s_i^2)\le\Theta_N .
\]
Since $\Theta_N<0$ and the entropy tends to zero at every regular
point as $c\searrow0$, $x_\infty$ is terminal. Hence
$\Nash_{x_\infty}(c)=\Theta_N$ for every $c>0$.

Suppose first that $s_i\to s>0$. Translation along the axis and
self-similarity give (i) for large $i$. In case (ii),
$\mathfrak t(y_i^*)\ge\mathfrak t(x_i^*)-\delta_i s_i^2$,
so any limit of $y_i^*$ has nonnegative time and is therefore
terminal. Equation \eqref{eq:terminal-distance} and
Lemma~\ref{lem:outer} give
\[
 \frac{|\vec u_i(y_i^*)-\vec u_i(x_i^*)|}{s_i}\longrightarrow1,
 \qquad
 \frac{\mathfrak t(y_i^*)-\mathfrak t(x_i^*)}{s_i^2}\longrightarrow0 .
\]
This is a contradiction in either case.

Suppose now that $s_i\to0$. For each fixed $c>0$ and all large $i$,
\[
 \Nash_{x_i^*}(1)\le\Nash_{x_i^*}(cs_i^2)
                 \le\Nash_{x_i^*}(\delta_i s_i^2).
\]
The lower bound tends to $\Theta_N$, and \eqref{eq:pinch} bounds
the last term by $\Theta_N+\delta_i$. Thus \eqref{eq:inner-N}
holds and Lemma~\ref{lem:inner} gives (i). The required time interval is available since $T_i\to\infty$.
In the rescaled flows the points $y_i^*$ in case (ii) are at distance
one and their times are at least $-\delta_i$.
Any limit is terminal. By \eqref{eq:inner-map} and
\eqref{eq:terminal-distance} the two ratios above again tend to one
and zero, respectively. This proves the theorem for closed Ricci flows.

For a noncollapsed Ricci flow limit space, again take $r=1$ and
$\mathfrak t(p)=0$. Choose $0<\epsilon'<\epsilon$ so small that at
any fixed scale $s>0$, $(N,d,\epsilon',s)$-cylindricity on a defining
sequence implies $(N,d,\epsilon,s)$-cylindricity in the limit.
Let $\delta_0$ be the constant for closed Ricci flows with accuracy
$\epsilon'$. Choose $0<\delta<\delta_0$ sufficiently small, with
$\delta^{-1}>1+4\epsilon^{-1}$, so that $(N,d,\delta,1)$-cylindricity
at $p$ implies $(N,d,\delta_0,1)$-cylindricity at the approximating
points $p_i^*$ for all large $i$. Both choices follow from the
convergence observation in Section~\ref{sec:prelim} by a diagonal
argument at unit scale. By the uniform bounds and interior estimates,
we obtain along a subsequence a single limiting heat flow map $\vec u$
satisfying \eqref{eq:quant-Lip} by \eqref{eq:heat-Lip} and the
discussion following it. Now fix $x,s$ as in \eqref{eq:pinch} and take
$x_i^*\to x$. If $0<s_i\le2$ and $s_i\to s$, then
$\delta_0s_i^2>\delta s^2$ for large $i$. By monotonicity and
\cite[Lemma 7.2]{FLspace},
\[
 \Nash_{x_i^*}(\delta_0s_i^2)\le\Nash_{x_i^*}(\delta s^2)
                                      \le\Theta_N+\delta_0 .
\]
Taking $s_i=s$ gives (i) by the choice of $\epsilon'$, since
$\mathfrak t(x)-\epsilon^{-1}s^2>-1-4\epsilon^{-1}>-\delta^{-1}$.
For (ii), take $y_i^*\to y$ and $s_i=d_i^*(x_i^*,y_i^*)$.
Since $\mathfrak t(y)-\mathfrak t(x)+\delta_0s^2
\ge(\delta_0-\delta)s^2>0$, the time hypothesis holds for large $i$.
Passing to the limit gives \eqref{eq:pair}. Returning to scale $r$
and multiplying the map by $r$ proves the theorem.
\end{proof}

\begin{proof}[Proof of Theorem~\ref{thm:main}]
Choose $r_i\searrow0$ realizing the tangent flow $\Cyl_N^d$ at $p$.
For sufficiently large $i_0$, fix the heat flow map $\vec w$
constructed in the proof of Theorem~\ref{thm:quantitative} at scale
$r_{i_0}$ with accuracy $1/4$. The approximating heat flow maps
$\vec w_j$ satisfy $|\nabla\vec w_j|\le C$ on the closed Ricci flows.
Indeed, the cutoff data $\chi(|\vec x|/L)\vec x$ in Lemma~\ref{lem:outer}
have uniformly bounded gradients. By \eqref{eq:smooth-bochner} and
the maximum principle, this bound is preserved under the heat flow.
It is invariant under simultaneous rescaling of distances and map
values and passes to $\vec w$ by smooth convergence on the regular
part. For $p_j^*\to p$, the matrices $J_{\vec w_j}(\tau)$
in \eqref{spec:gram} based at $p_j^*$ are thus uniformly bounded
and, by \eqref{eq:smooth-bochner}, nondecreasing in $\tau$ as quadratic
forms. Both properties pass to $J_{\vec w}(\tau)$ by convergence
of the kernel mass at each fixed sufficiently small $\tau>0$. Hence
$G=\lim_{\tau\searrow0}J_{\vec w}(\tau)$ exists.
On rescaling by $r_i^{-1}$, $(\vec w-\vec w(p))/r_i$ subconverges
smoothly on compact subsets of the regular past and continuously at
terminal points by \eqref{eq:quant-Lip} and interior estimates.
By convergence of the kernel mass, the limit has Gram matrix
$\lim_i J_{\vec w}(r_i^2\tau)=G$ for every $\tau>0$.
Thus the limit has zero Hessian by the integrated form of
\eqref{eq:smooth-bochner} and hence equals $A\vec x$ with
$AA^{\mathsf T}=G$, as at the end of Lemma~\ref{lem:inner}.
For any unit vector $\xi\in\R^d$, choose $z_i$ converging to the
terminal point $\xi$ in these rescalings. Then $d_Z(p,z_i)/r_i\to1$
by \eqref{eq:terminal-distance} and
$\mathfrak t(z_i)-\mathfrak t(p)=o(r_i^2)$. By \eqref{eq:limiting-N}
we may apply \eqref{eq:pair} to $p,z_i$, giving $|A\xi|\geq3/4$.
Thus $\vec u=G^{-1/2}(\vec w-\vec w(p))$ satisfies
\eqref{eq:main-normalization} and, after an orthogonal change of
the axial coordinates, $\vec u/r_i\to\vec x$.

Suppose that for some $0<\epsilon<1$, every neighborhood of $p$
contains a pair of points in $\mathcal S_N^d$ violating
\eqref{eq:main-bilip} or \eqref{eq:main-time}. Choose such a pair
$x_i,y_i\in\mathcal S_N^d\cap B_Z(p,r_i/i)$ with
$\mathfrak t(x_i)\leq\mathfrak t(y_i)$. Put $\ell_i=d_Z(x_i,y_i)$.
For every fixed $c>0$ and all large $i$, \cite[Lemma~7.2]{FLspace}
and \eqref{eq:limiting-N} give
\[
 \Theta_N\longleftarrow\Nash_{x_i}(r_i^2)
 \leq\Nash_{x_i}(c\ell_i^2)\leq\Theta_N .
\]
At scale $r_i$ we have $x_i\to o$ and apply Lemma~\ref{lem:inner}
to $\vec u/r_i$ at $x_i$ with $s_i=\ell_i/r_i\to0$.
By a diagonal argument, we choose the approximating closed Ricci
flows so that the above convergence holds and the errors at the
original scale are $o(\ell_i)$ in distances and map values,
$o(\ell_i^2)$ in times and $o(1)$ in $\Nash_{x_i}(r_i^2)$ and
$\Nash_{x_i}(\ell_i^2/i)$. Thus \eqref{eq:inner-N} follows by
monotonicity.
At scale $\ell_i$ about $x_i$, any limit of $y_i$ has nonnegative
time and is therefore terminal at distance one from $o$. Thus
\eqref{eq:inner-map} and \eqref{eq:terminal-distance} give
\[
 \frac{|\vec u(y_i)-\vec u(x_i)|}{\ell_i}\longrightarrow1,\qquad
 \frac{\mathfrak t(y_i)-\mathfrak t(x_i)}{\ell_i^2}\longrightarrow0,
 \qquad\text{a contradiction.}\qedhere
\]
\end{proof}

\begin{corollary}\label{cor:intro-atlas}
At each $p\in\mathcal S_N^d$, for all sufficiently small $r>0$,
$E=\mathcal S_N^d\cap B_Z(p,r)$ satisfies
\begin{equation}\label{eq:dimension-measure}
 \mathscr H^d_{d_Z}(E)\le Cr^d,\qquad
 |B_Z(E,s)|\le Cr^ds^{n+2-d}\qquad(0<s<r/2),
\end{equation}
where $C=C(n,d)$. In particular, $E$ has finite upper $d$-dimensional
Minkowski content and $\dim_{\mathscr M}E\le d$ in the sense of
\textup{\cite[Definition 8.9]{FLspace}}. The stratum $\mathcal S_N^d$ is
horizontally parabolic $d$-rectifiable.
\end{corollary}
\begin{proof}
Choose a chart with $\epsilon=1/4$ and take $r$ small enough that
$\mathfrak t(p)-2r^2\in\mathbb I^-$. The image of any $s$-separated
subset of $E$ is $3s/4$-separated in a Euclidean ball of radius
$2r$. Thus a maximal such set has at most $C(d)(r/s)^d$ members.
The balls of radius $s$ about them cover $E$. Letting $s\searrow0$
gives the Hausdorff measure estimate. For each center $x_j$, we have
$\mathfrak t(x_j)-4s^2>\mathfrak t(p)-2r^2$ by
\eqref{eq:parabolic-time}. Thus the balls of radius $2s$ cover
$B_Z(E,s)$ and each has volume at most $C(n)s^{n+2}$ by
\cite[Proposition 5.34]{FLspace}. This proves \eqref{eq:dimension-measure}.

For any $0<\epsilon<1$, the charts given by Theorem~\ref{thm:main}
satisfy both \eqref{eq:main-bilip} and \eqref{eq:main-time}.
Their domains are relatively open in $\mathcal S_N^d$ and admit a
countable subcover by second countability. They are Borel in the
stratum and hence measurable for its Hausdorff measure. This proves
horizontal parabolic $d$-rectifiability by \cite[Definition 1.1]{FLsing}.
\end{proof}

\subsection*{Finite quotients}

Let $\Gamma$ act freely on $N\times\R^d$ as in Section~\ref{sec:prelim}.
For $\gamma(y,\vec x)=(I_\gamma y,A_\gamma\vec x)$ set
\begin{equation}\label{eq:quotient-spine}
 V_\Gamma=\{v\in\R^d:A_\gamma v=v\text{ for every }\gamma\in\Gamma\},
 \qquad k=\dim V_\Gamma.
\end{equation}
With $\Cyl_{N,\Gamma}^d$ based at the terminal origin, define
\begin{equation}\label{eq:quotient-stratum}
 \mathcal S_{N,\Gamma}^d=\{x\in Z_{\mathbb{I}^-}:\text{some tangent flow at }x
                         \text{ is isometric to }\Cyl_{N,\Gamma}^d\}.
\end{equation}
For the corresponding notions of quotient cylindrical points and
strata, see \cite[Definitions~5.24--5.26]{FLsing}.

\begin{proposition}\label{prop:finite-quotients}
If $k\geq1$, the conclusions of Theorem~\ref{thm:main} hold on
$\mathcal S_{N,\Gamma}^d$ with a limiting heat flow taking values in
$V_\Gamma\cong\R^k$. Moreover, $\mathcal S_{N,\Gamma}^d$ is horizontally
parabolic $k$-rectifiable. If $k=0$, every point of
$\mathcal S_{N,\Gamma}^d$ is isolated in this set. In particular,
the set is countable in this case.

In either case, for every $p\in\mathcal S_{N,\Gamma}^d$ and all
sufficiently small $r>0$, the set $E=\mathcal S_{N,\Gamma}^d\cap B_Z(p,r)$
satisfies
\begin{equation}\label{eq:quotient-measure}
 \mathscr H^k_{d_Z}(E)\leq Cr^k,\qquad
 |B_Z(E,s)|\leq Cr^k s^{n+2-k}\qquad(0<s<r/2),
\end{equation}
where $C=C(n,k)$. In particular, $E$ has finite upper $k$-dimensional
Minkowski content and $\dim_{\mathscr M}E\leq k$.
\end{proposition}

\begin{proof}
Let $\pi:N\times\R^d\to(N\times\R^d)/\Gamma$ be the quotient map.
We take all lifts on the comparison domains $N_R/\Gamma$.
A normalized metric--potential pair $(g_\Gamma,f_\Gamma)$ lifts to
\[
 (\pi^*g_\Gamma,\pi^*f_\Gamma+\log|\Gamma|).
\]
The normalized lifted measure is $|\Gamma|^{-1}\pi^*\dd\mu_\Gamma$.
The model entropy is $\Theta_\Gamma=\Theta_N-\log|\Gamma|$.
Covering integration preserves the weighted norms and the entropy
defect relative to the corresponding model.

As in the proof of \cite[Theorem 8.6]{Generalized}, we carry out
the construction of Lemma~\ref{blk:input} on the lifted domains. The spatial
gauge, the path of reference isometries, the extension and the
kernel projection are equivariant. In particular the gauge
translations lie in $V_\Gamma$, and the projection takes values in
$K_N^\Gamma\oplus K_+^\Gamma$ for the diagonal action of $\Gamma$.
The exterior probability estimates and the entropy identity on the
whole slice are applied on the original closed Ricci flow. Thus
Lemma~\ref{blk:summability} applies to the gaps
$\Theta_\Gamma-\W_{x^*}(\tau_j)$. The invariant pairings still
satisfy $\mathcal O(G_b)=b$ for $b\in K_N^\Gamma$. The proof of
Proposition~\ref{blk:uniform} gives \eqref{blk:parameter-bound}
and \eqref{blk:total-bound} on the lifted domains, hence
also \eqref{blk:local-sum}. Thus
Corollary~\ref{blk:sequence} applies to the lifts. Since the
quotient also has volume growth of order $R^d$, the same argument
as in Lemma~\ref{lem:inner} identifies the limiting shrinker space.

The $1/2$-eigenspace on the quotient consists of the linear functions
with coefficients in $V_\Gamma$. For $k\ge1$, take an orthonormal
basis of $V_\Gamma$ and descend the functions
$\chi(\vec x/L)\langle v,\vec x\rangle$ of
Lemma~\ref{vf:spectral} for the basis vectors $v$. The proof of
Lemma~\ref{spec:endpoints} now gives \eqref{spec:endpoint-bounds}
with $q_k$ and $q_{k+1}$ in place of $q_d$ and $q_{d+1}$, since
the next eigenvalue on the invariant subspace is at least
$m/(2(m-1))$. We apply Proposition~\ref{spec:finite} with $k$
components, starting in Lemma~\ref{lem:outer} with the orthogonal
projection of $\vec x$ onto $V_\Gamma$.

It remains to identify the possible centers on the terminal slice.
By the quotient kernel formula in Section~\ref{sec:prelim}, the
normalized lift of the kernel based at $[\vec z]$ is the
product of normalized compact volume and the probability density
\[
 p_{\vec z,\tau}(\vec x)=\frac1{|\Gamma|}
   \sum_{\gamma\in\Gamma}(4\pi\tau)^{-d/2}
   \exp\left(-\frac{|\vec x-A_\gamma\vec z|^2}{4\tau}\right).
\]
This follows by pushing down a product kernel and averaging its
lifts. Set $h(p)=-\int_{\R^d}p\log p\,\dd\vec x$. Since the normalized
lifts have the same compact factor, the lifted potential at time
$-\tau$ is $c_\tau-\log p_{\vec z,\tau}$, where $c_\tau$ is
independent of $\vec z$. Integrating against the normalized lifts
and subtracting the value at the origin cancels both $c_\tau$ and
the shift $\log|\Gamma|$. Thus
\[
 \Nash_{[\vec z]}(\tau)-\Nash_{[0]}(\tau)
 =h(p_{\vec z,\tau})-h(p_{0,\tau}).
\]
Since $\Nash_{[0]}(\tau)=\Theta_\Gamma$ and each Gaussian in the
average is a translate of $p_{0,\tau}$, concavity of $-a\log a$
gives $\Nash_{[\vec z]}(\tau)\geq\Theta_\Gamma$. By strict concavity,
equality holds precisely when all the centers $A_\gamma\vec z$
coincide, equivalently when $\vec z\in V_\Gamma$.
If the prescribed tangent occurs at $[\vec z]$, then
\eqref{eq:limiting-N} gives the reverse inequality. Conversely,
translations by vectors in $V_\Gamma$ descend to the quotient,
and self-similarity gives the prescribed tangent at each such
point. Hence the terminal points of this type form exactly the
image of $V_\Gamma$.

To place both limiting points in the image of $V_\Gamma$, we
impose \eqref{eq:pinch} at each point with $\Theta_N$ replaced by
$\Theta_\Gamma$. In the proof of Theorem~\ref{thm:quantitative},
the limit of $x_i^*$ before rescaling by $s_i^{-1}$ then belongs
to the image of $V_\Gamma$ and can be translated to the origin.
When $s_i\to0$, the same argument gives \eqref{eq:inner-N} with
$\Theta_\Gamma$ in place of $\Theta_N$.

In either case, the time condition places the limit $[\vec z]$ of $y_i^*$ on the terminal
slice of the corresponding cylinder. The entropy bound at $y_i^*$
gives $\Nash_{[\vec z]}(\tau)\le\Theta_\Gamma$ for every fixed
$\tau>0$, so $[\vec z]$ also belongs to the image of $V_\Gamma$.
Between such points
projection onto $V_\Gamma$ realizes the distance, by the coupling
and projection argument of \eqref{eq:terminal-distance}. This
proves the pair estimate for $k\ge1$. For $k=0$ two such limiting
points at positive distance cannot exist. We pass to noncollapsed
Ricci flow limit spaces by the argument at the end of the proof
of Theorem~\ref{thm:quantitative}.

Finally, \eqref{eq:limiting-N} gives both entropy conditions on
$\mathcal S_{N,\Gamma}^d$. For $k\geq1$, the proof of
Theorem~\ref{thm:main} gives the asserted charts.
In the normalization argument we test \eqref{eq:pair} against
points converging to unit vectors in $V_\Gamma$, for which the second
entropy condition follows from monotonicity and convergence of the
pointed Nash entropy to $\Theta_\Gamma$ at the fixed rescaled backward
time $\delta/2$ \cite[Lemma~7.2]{FLspace}.
A chart with
distortion parameter $1/4$ maps any $s$-separated subset of $E$
to a $3s/4$-separated subset of a ball of radius $2r$ in $V_\Gamma$.
Thus there are at most $C(k)(r/s)^k$ points, and the proof of
Corollary~\ref{cor:intro-atlas} gives \eqref{eq:quotient-measure}
and horizontal parabolic $k$-rectifiability. For $k=0$ we have
$E=\{p\}$ for all sufficiently small $r$. Thus the stratum is
discrete and hence countable by second countability of $Z$.
In this case \eqref{eq:quotient-measure} follows from
$\mathscr H^0_{d_Z}(E)=1$ and the volume bound for $B_Z(p,s)$
in \cite[Proposition 5.34]{FLspace}.
\end{proof}

\section{\texorpdfstring{$L^1$}{L\string^1}-curvature estimates}\label{sec:selection}

We first state a local $L^1$-curvature estimate.
For a closed Ricci flow on an interval $I$ containing
$[-T,0]$, where $0<T<\infty$, and $x^*\in M\times\{0\}$, set
\[
 D(x^*,r)=B^*(x^*,r)\cap(M\times\{0\}).
\]
Here $B^*$ is defined by \eqref{eq:ambient-distance} on the
restriction to $[-T,0]$. The curvature radius $r_{\Rm}$ is
computed on the full interval $I$.

\begin{theorem}\label{thm:local}
Let $(M^n,g(t))_{t\in I}$ be a closed Ricci flow with entropy bounded
below by $-Y$ and $[-T,0]\subset I$. For $x^*\in M\times\{0\}$
and $r>0$ with $100r^2\le T$, we have
\begin{equation}\label{eq:local}
 \int_{D(x^*,r)}r_{\Rm}^{-2}\,\dV_{g(0)}\le C(n,Y)r^{n-2}.
\end{equation}
\end{theorem}

Assuming Theorem~\ref{thm:local}, the proof of
Theorem~\ref{thm:global} is straightforward.

\begin{proof}[Proof of Theorem~\ref{thm:global}]
Perelman's monotonicity \cite{Perelman} gives a lower bound $-Y$
for the pointed Nash entropy depending only on $n,g(-T),T$. The
scalar curvature lower bound and the volume evolution give
$\sup_{-T\le t<0}|M|_t<\infty$.

Fix $r=\sqrt T/20$ and $-T/2\le t<0$. Translate $t$ to zero and
use the preceding interval of length $T/2$ to define the balls
$D(x^*,r)$. A maximal $r$-separated subset of the translated slice
has uniformly bounded cardinality. Indeed, the spacetime balls of
radius $r/2$ about its points are disjoint, each has volume at least
$c(n,Y)r^{n+2}$ by \cite[Proposition 3.15(ii)]{FLspace}, and the
total spacetime volume is bounded. Summing \eqref{eq:local} over
the resulting cover and using $|\Rm|\le r_{\Rm}^{-2}$ gives
\eqref{eq:global}. For $-T\le t\le -T/2$ the estimate follows from
smoothness on $[-T,-T/4]$.
\end{proof}

For $4r^2\le T$, \cite[Proposition~3.15]{FLspace} applied to the
restriction to $[-T,0]$ gives
\begin{equation}\label{eq:vol}
 |D(x^*,r)|_0\le C(n)r^n,\qquad
 c(n,Y)r^{n+2}\le|B^*(x^*,r)|\le C(n)r^{n+2}.
\end{equation}
In particular, if
$100r^2\le T$, any subset of $D(x^*,r)$ can be covered by at most
$C(n,Y)(r/s)^{n+2}$ balls $D(y^*,s)$ with centers in the subset,
for $0<s\le r$. Indeed, the spacetime balls of radius $s/2$
centered at a maximal $s$-separated set are disjoint and contained
in $B^*(x^*,2r)$.

\subsection*{Selection by the pointed Nash entropy}

Consider all closed Ricci flows in Theorem~\ref{thm:local} with
$n,Y$ fixed and $I,T$ arbitrary. Set
\[
 F(x^*,r)=r^{2-n}\int_{D(x^*,r)}r_{\Rm}^{-2}\,\dV_{g(0)},\qquad
 e_L(x^*,r)=\inf_{w^*\in D(x^*,4r)}\Nash_{w^*}(L^2r^2),
\]
where $L\ge1$ and $100L^2r^2\le T$. Suppose that \eqref{eq:local} fails. Define
\begin{equation}\label{eq:E}
 E=\sup\left\{a\in[-Y,0]\ \bigg|\ \sup_{e_1(x^*,r)\ge a} F(x^*,r)=\infty\right\},
\end{equation}
where the inner supremum is taken over all such flows and all
admissible pairs $(x^*,r)$. The set in \eqref{eq:E} contains $-Y$.
If $e_1(x^*,r)\ge-\eps_n$, then Bamler's $\epsilon$-regularity theorem
\cite[Theorem 10.2]{BamlerEntropy} applied on the full interval $I$
gives $r_{\Rm}\ge\eps_n r$ on $D(x^*,r)$. Thus \eqref{eq:vol} gives $E<0$.

For $b>0$ with $E+b\le0$, the definition of $E$ gives
\[
 C_b:=\sup_{e_1(x^*,r)\ge E+b}F(x^*,r)<\infty.
\]
Conversely, by \eqref{eq:E}, the supremum of $F$ under $e_1\ge a$
is infinite for every $a<E$. We claim that this remains true if
we replace $e_1$ by $e_L$ for any fixed $L\ge1$.
Indeed, cover $D(x^*,r)$ by at most $C(n,Y,L)$
balls $D(y^*,r/(8L))$ centered in it. Since
$D(y^*,r/(2L))\subset D(x^*,4r)$ and $L^2(r/(8L))^2=r^2/64$,
monotonicity gives
\[
 e_L(y^*,r/(8L))\ge e_1(x^*,r).
\]
A bound for $F$ under $e_L\ge a$ would therefore give a bound
under $e_1\ge a$ by summing the integrals on the smaller balls.

For each $i\ge1$, fix a closed Ricci flow
$(M_i^n,\tilde g_i(t))_{t\in\tilde I_i}$ and an interval
$[-\tilde T_i,0]\subset\tilde I_i$ for which the supremum of $F$
under $e_i\ge E-1/i$ exceeds $2i$. On this Ricci flow, choose an
admissible pair $(x_i^*,r_i)$ satisfying the same entropy bound
and attaining at least half this supremum. Set
\[
 I_i=r_i^{-2}\tilde I_i,\qquad T_i=r_i^{-2}\tilde T_i,\qquad
 g_i(t)=r_i^{-2}\tilde g_i(r_i^2t),\quad t\in I_i.
\]
The restrictions of the rescaled Ricci flows to $[-T_i,0]$ belong
to $\mathcal M(n,Y,T_i)$. They define the spacetime distances $d_i^*$
on $M_i\times\mathbb I_i$, where $\mathbb I_i=[-0.98T_i,0]$, and
the balls $D_i$ on the last slice. Write $\rho_i(x^*)=r_{\Rm,i}(x^*)$
for the curvature radius computed on $I_i$. By scaling invariance,
$F_i:=F(x_i^*,1)$ on the rescaled Ricci flow equals $F(x_i^*,r_i)$ on
the original Ricci flow. Thus $T_i\ge100i^2$, $F_i>i$ and
\begin{align}
 \Nash_{w^*}(i^2)&\ge E-1/i &&\text{for }w^*\in D_i(x_i^*,4),\label{eq:selection}\\
 F(y^*,s)&\le 2F_i &&\text{for }y^*\in D_i(x_i^*,1),\quad 0<s\le1/2. \label{eq:max}
\end{align}
Indeed, $D_i(y^*,4s)\subset D_i(x_i^*,4)$ and $i^2s^2\le i^2$, so the pair $(y^*,s)$ is admissible for the same supremum.

\subsection*{The limiting measure and the shrinking cylinder}

By \cite[Theorem 3.21 and Remark 3.24]{FLspace}, after passing to a
subsequence we have
\[
 (M_i\times\mathbb I_i,d_i^*,x_i^*,\mathfrak t_i)
 \xrightarrow{\mathrm{pGH}}(Z,d_Z,x_\infty,\mathfrak t),
\]
where $(Z,d_Z,x_\infty,\mathfrak t)$ is a noncollapsed Ricci flow
limit space with $\mathfrak t(Z)=(-\infty,0]$. Realize this convergence
by isometric embeddings into a common proper metric space $(W,d_W)$
and identify the spaces with their images. Since $x_i^*\to x_\infty$,
the probability measures
\[
 \mu_i=F_i^{-1}\mathbf 1_{D_i(x_i^*,1)}\rho_i^{-2}\,\dV_{g_i(0)}
\]
are supported in a common compact subset of $W$. Passing to a further
subsequence, we have $\mu_i\rightharpoonup\mu$ on $W$. By convergence
of the time functions,
\[
 \supp\mu\subset\{z\in Z_0:d_Z(z,x_\infty)\le1\}.
\]

\begin{lemma}\label{lem:measure}
We have $\mathrm{dim}_{\mathscr H}\supp\mu\ge n-2$ with respect to $d_Z$.
Furthermore,
\begin{equation}\label{eq:constant}
 \Nash_z(\tau)=E\qquad\text{for every }z\in\supp\mu\text{ and }\tau>0.
\end{equation}
\end{lemma}
\begin{proof}
Fix $z\in\supp\mu$ and put $U_s=B_W(z,s)$. Since every $U_s$ has
positive $\mu$-measure, weak convergence allows us to choose
$z_i^*\in D_i(x_i^*,1)$ with $z_i^*\to z$ in $W$. For each fixed
$0<s\le1/2$ we have
${U_{s/2}\cap(M_i\times\{0\})\subset D_i(z_i^*,s)}$ for all large $i$.
Since $U_{s/2}$ is open, weak convergence and \eqref{eq:max} give
\[
 0<\mu(B_Z(z,s/2))\le\liminf_{i\to\infty}\mu_i(U_{s/2})
 \le s^{n-2}\liminf_{i\to\infty}\frac{F(z_i^*,s)}{F_i}\le 2s^{n-2}.
\]
Thus every countable cover of $\supp\mu$ by balls $B_Z(w_j,s_j)$
with $w_j\in\supp\mu$ and $s_j\le1/4$ satisfies
\[
 1\le\sum_j\mu(B_Z(w_j,s_j))\le 2^{n-1}\sum_j s_j^{n-2}.
\]
Any ball meeting $\supp\mu$ lies in a ball of twice the radius
centered on $\supp\mu$. Thus $\mathscr H^{n-2}_{d_Z}(\supp\mu)>0$,
which proves the dimension bound.

The estimate on $U_{s/2}$ also gives $\liminf_i F(z_i^*,s)/F_i>0$.
Since $F_i\to\infty$, we obtain
\[
 F(z_i^*,s)\longrightarrow\infty\qquad\text{for every fixed }0<s\le1/2.
\]
Fix $\tau>0$. By \eqref{eq:selection}, monotonicity and
\cite[Lemma 7.2]{FLspace}, we have $\Nash_z(\tau)\ge E$.
Suppose that $\Nash_z(\tau)>E+2b$ for some $b>0$.
By \cite[Lemma 7.2]{FLspace}, applied to sequences converging to
$z$, there exists $0<s<\min\{\sqrt\tau,1/2\}$ such that
$\Nash_{w^*}(\tau)\ge E+b$ on $D_i(z_i^*,4s)$ for all large $i$.
Monotonicity now gives $e_1(z_i^*,s)\ge E+b$, so
$F(z_i^*,s)\le C_b$, a contradiction.
\end{proof}

We now identify $Z$. Let $(N,g_N)$ be $S^2$ or $\mathbb{RP}^2$ with
sectional curvature $1/2$. Set $v_N=|N|_{g_N}/(4\pi)$. Thus
$v_{S^2}=2$ and $v_{\mathbb{RP}^2}=1$. By the formulas following
\eqref{eq:model-cylinder},
the potential based at the terminal point $\vec a\in\R^{n-2}$ of $\Cyl_N^{n-2}$
and its entropy are
\begin{equation}\label{eq:model}
 \bar f_{\vec a}(\vec z,-\tau)=\log v_N+\frac{|\vec z-\vec a|^2}{4\tau},
 \qquad \Theta_N=\log v_N-1 .
\end{equation}

\begin{proposition}\label{prop:model}
The pointed limit $(Z,d_Z,x_\infty,\mathfrak t)$ is isometric to
$\Cyl_N^{n-2}$ based at the terminal origin for $N=S^2$ or
$\mathbb{RP}^2$, and $E=\Theta_N$. In particular, for each fixed
$R,\tau>0$,
\[
 \sup_{w^*\in D_i(x_i^*,R)}|\Nash_{w^*}(\tau)-\Theta_N|\longrightarrow0 .
\]
\end{proposition}
\begin{proof}
Fix $z\in\supp\mu$. By \eqref{eq:constant} and
\cite[Definitions 7.16 and D.4]{FLspace}, $(Z,d_Z,z,\mathfrak t)$ is
a Ricci shrinker space and $\supp\mu$ lies in its spine at time zero.
Let $\ell$ be the largest integer such that $\mathcal R_{-1}$ splits
off an $\R^\ell$-factor. By \cite[Definition 8.7, Lemma 8.5 and
Propositions D.6--D.8]{FLspace}, the spine at time zero is the
orbit of $z$ under the $\R^\ell$-translations and the orbit map
is bi-Lipschitz. Hence Lemma~\ref{lem:measure} gives
\[
 n-2\le\mathrm{dim}_{\mathscr H}\supp\mu\le\ell.
\]
Splitting off $n-2$ Euclidean factors, we obtain
$\mathcal R_{-1}=\Sigma^2\times\R^{n-2}$.

By \cite[Proposition 7.9 and the paragraph following Definition
7.16]{FLspace}, $\mathcal R_{-1}$ is connected and agrees with the
regular slice of the associated metric soliton. By
\cite[Definition 2.15(3) and Theorems 2.16(d) and 2.18]{Bamler},
the singular set of its intrinsic completion
$\overline\Sigma\times\R^{n-2}$ has Minkowski dimension at most $n-4$.
Any $p\in\overline\Sigma\setminus\Sigma$ would give an isometric
copy $\{p\}\times\R^{n-2}$ in this singular set, a contradiction.
Thus $\Sigma$ is complete.

At time $-1$, the Ricci shrinker equation gives
$f_z=f_\Sigma+|\vec z|^2/4$ after a Euclidean translation. Hence
$(\Sigma,g_\Sigma,f_\Sigma)$ is a complete two-dimensional Ricci
shrinker. It is well known that such a Ricci shrinker is either the
Gaussian plane or a round $S^2$ or $\mathbb{RP}^2$ of sectional
curvature $1/2$ (see, for instance, \cite[Section 9.2]{LiBook}).
In the first case the product is Gaussian, contrary to $E<0$.
Thus $\Sigma=N$ for one of the two round surfaces, and normalization
of the potential gives \eqref{eq:model} at $\tau=1$ and $E=\Theta_N$.

The regular slice $\mathcal R_{-1}$ now has bounded scalar curvature.
As in the proof of Lemma~\ref{lem:inner}, \cite[Theorem 2.18]{Bamler}
and \cite[Theorems 4.27 and 7.19]{FLspace} identify the entire
negative-time part of $Z$, with its spacetime distance, with the
shrinking product. Taking the spacetime completion gives $Z=\Cyl_N^{n-2}$.
Every terminal point has entropy $\Theta_N$. Translating along the
Euclidean factor, we may take $x_\infty$ to be the origin.
Any sequence $w_i^*\in D_i(x_i^*,R)$ has a subsequence converging
to a terminal point.
Thus \cite[Lemma 7.2]{FLspace} gives the uniform convergence.
\end{proof}

\subsection*{The covering argument}

\begin{proof}[Proof of Theorem~\ref{thm:local}]
Write $\Theta=\Theta_N=E$ and take $\delta$ from
Theorem~\ref{thm:quantitative} with $\epsilon=1/4$. By
Proposition~\ref{prop:model}, $x_i^*$ is $(N,n-2,\delta,1)$-cylindrical
on the restriction to $[-T_i,0]$ for all large $i$. Let $\vec u_i$
be the resulting heat flow map. All centers below lie at time zero.

Fix $0<\eta<\min\{\delta,-\Theta\}$ and $A>\delta^{-1/2}$.
For $w^*\in D_i(x_i^*,1)$, let $q(w^*)$ be the largest $q\in(0,1)$
satisfying
\begin{equation}\label{eq:q}
 \Nash_{w^*}(q^2)=\Theta+\eta.
\end{equation}
These radii exist for all large $i$ by continuity, since
$\Nash_{w^*}(\tau)\to0$ as $\tau\searrow0$ on each closed Ricci flow
and $\Nash_{w^*}(1)\to\Theta$ uniformly by Proposition~\ref{prop:model}.

If $w^*,y^*\in D_i(x_i^*,1)$ and $s=d_i^*(w^*,y^*)\ge Aq(w^*)$, then
\begin{equation}\label{eq:scale-pinch}
 \Nash_{w^*}(\delta s^2)\le\Nash_{w^*}(q(w^*)^2)=\Theta+\eta.
\end{equation}
Thus Theorem~\ref{thm:quantitative}\textup{(ii)} gives
\begin{equation}\label{eq:sep}
 d_i^*(w^*,y^*)\ge Aq(w^*)\quad\Longrightarrow\quad
 |\vec u_i(w^*)-\vec u_i(y^*)|\ge\frac12 d_i^*(w^*,y^*).
\end{equation}

For $q=q(w^*)$, the Lipschitz estimate in
\cite[Propositions 3.17--3.18]{FLspace} gives
\[
 |\Nash_{y^*}(q^2)-\Nash_{w^*}(q^2)|
 \le C(n)\frac{d_i^*(w^*,y^*)}{q}
 \qquad\text{if }d_i^*(w^*,y^*)<q/\sqrt2.
\]
Indeed, after rescaling by $q^{-2}$ we may restrict the Ricci flow
to $[-100,0]$, since distances less than one at time zero use only
comparison times in $[-1,0]$ by \eqref{eq:ambient-distance}.
Choose $a>0$ with $20a<1/\sqrt2$ and $20C(n)a\le\eta/2$.
By \eqref{eq:q}, we have $\Nash_{y^*}(q^2)\ge\Theta+\eta/2$ for
$y^*\in D_i(w^*,20a q)$. Monotonicity then gives
\begin{equation}\label{eq:gain}
 e_1(w^*,5a q(w^*))\ge\Theta+\frac{\eta}{2}
 \qquad\text{for every }w^*\in D_i(x_i^*,1).
\end{equation}

By the Vitali covering lemma, choose disjoint balls $D_i(w_j^*,a q_j)$
with $w_j^*\in D_i(x_i^*,1)$ and $q_j=q(w_j^*)$ such that
\[
 D_i(x_i^*,1)\subset\bigcup_j D_i(w_j^*,5a q_j).
\]
We claim that the Euclidean balls
\[
 B_j=B_{\R^{n-2}}\big(\vec u_i(w_j^*),a q_j/5\big)
\]
have uniformly bounded overlap. Suppose $B_j\cap B_\ell\ne\varnothing$
for $j\ne\ell$. By disjointness of the balls on the time slice,
$d_{j\ell}:=d_i^*(w_j^*,w_\ell^*)\ge a\max\{q_j,q_\ell\}$. Hence
\[
 |\vec u_i(w_j^*)-\vec u_i(w_\ell^*)|
 <\frac a5(q_j+q_\ell)\le\frac25d_{j\ell}.
\]
Applying \eqref{eq:sep} at the center with the smaller radius gives
$d_{j\ell}<A\min\{q_j,q_\ell\}$.

Consider any finite collection of the $B_j$ with a common point
and choose $j_0$ so that $q_{j_0}$ is minimal. The corresponding
centers $w_j^*$ lie in $D_i(w_{j_0}^*,Aq_{j_0})$ and are
$a q_{j_0}$-separated. The disjoint spacetime balls of radius
$a q_{j_0}/2$ about them lie in $B_i^*(w_{j_0}^*,2Aq_{j_0})$.
Since $A$ is fixed and $q_{j_0}<1$, we have
$4(2Aq_{j_0})^2\le T_i$ for all large $i$. By \eqref{eq:vol},
the number of balls in this family is at most
$C(n,Y)(A/a)^{n+2}$. This proves the claim. By \eqref{eq:quant-Lip}, all the $B_j$
lie in a ball of uniformly bounded radius about $\vec u_i(x_i^*)$.
Comparing Euclidean volumes, we obtain
\begin{equation}\label{eq:pack}
 \sum_j q_j^{n-2}\le C.
\end{equation}

Since $\Theta=E$, \eqref{eq:gain} and \eqref{eq:E} give
$F(w_j^*,5a q_j)\le C_{\eta/2}$. Summing over the covering and
using \eqref{eq:pack}, we obtain
\[
 F_i\le\sum_j(5a q_j)^{n-2}F(w_j^*,5a q_j)
 \le C_{\eta/2}(5a)^{n-2}\sum_j q_j^{n-2}\le C.
\]
This contradicts $F_i>i$ and proves Theorem~\ref{thm:local}.
\end{proof}

\subsection*{Local $L^1$-curvature estimate for noncollapsed Ricci flow limit spaces}

We conclude with a local integral estimate on the regular part of
each time slice, extending the four-dimensional estimate in
\cite[Remark 6.32]{FLsing}.

\begin{corollary}\label{cor:limit}
Let $(Z,d_Z,\mathfrak t)$ be an $n$-dimensional noncollapsed Ricci
flow limit space with entropy bounded below by $-Y$.
Suppose $x\in Z_{t_0}$, $r>0$ and $t_0-2r^2\in\mathbb I^-$.
Then for every $t\in\mathbb I^-$,
\[
 \int_{B_Z(x,r)\cap\mathcal R_t}|\Rm|\,\dV_{g_t^Z}
 \le\int_{B_Z(x,r)\cap\mathcal R_t} r_{\Rm}^{-2}\,\dV_{g_t^Z}
 \le C(n,Y)r^{n-2},
\]
where $r_{\Rm}$ is defined as in \textup{\cite[Definition 7.4]{FLspace}}.
\end{corollary}
\begin{proof}
Fix a nonempty compact set $K\subset B_Z(x,r)\cap\mathcal R_t$.
By \eqref{eq:parabolic-time}, $|t-t_0|<r^2$, so $t-r^2\in\mathbb I^-$.
Choose $x_i^*\to x$ on a defining sequence of closed Ricci flows
in $\mathcal M(n,Y,T)$. By \cite[Theorem 5.2]{FLspace}, the images
$K_i$ of $K$ under the smooth convergence maps lie in
$B_i^*(x_i^*,r)\cap(M_i\times\{t\})$ for all large $i$.

Set $a=r/10$ and take a maximal $a$-separated subset of $K_i$.
The spacetime balls of radius $a/2$ about its points are disjoint
and lie in $B_i^*(x_i^*,r+a/2)$. Since $(r+a/2)^2<2r^2$,
\cite[Proposition 3.15]{FLspace} bounds the number of points by
$C(n,Y)$. Translate $t$ to zero and apply Theorem~\ref{thm:local}
at each center with the preceding interval of length $100a^2=r^2$.
By \eqref{eq:ambient-distance}, membership in a ball of radius $a$
on this slice depends only on comparison times in $[t-a^2,t]$.
Thus summing \eqref{eq:local} over the cover gives
\[
 \int_{K_i}r_{\Rm,i}^{-2}\,\dV_{g_i(t)}\le C(n,Y)r^{n-2}.
\]

At each point of $K$ with $r_{\Rm}\le r$, the curvature radii
converge by \cite[Lemma 7.5]{FLspace}, since
$t-r_{\Rm}^2\in\mathbb I^-$. Fatou's lemma and smooth convergence
of the volume forms give the desired bound on this part of $K$.
On the remaining part use $r_{\Rm}^{-2}\le r^{-2}$ and
\cite[Proposition 5.35]{FLspace}. Exhausting
$B_Z(x,r)\cap\mathcal R_t$ by compact sets completes the proof.
\end{proof}

\bigskip
\noindent Yu Li, Institute of Geometry and Physics, University of Science and Technology of China, No.\ 96 Jinzhai Road, Hefei, Anhui Province, 230026, China; Hefei National Laboratory, No.\ 5099 West Wangjiang Road, Hefei, Anhui Province, 230088, China; E-mail: \href{mailto:yuli21@ustc.edu.cn}{yuli21@ustc.edu.cn}.
\end{document}